\RequirePackage{fix-cm}
\documentclass[11pt,a4paper,reqno]{amsart}
\usepackage{iftex}
\ifPDFTeX
  \usepackage[T1]{fontenc}
\fi
\usepackage{lmodern}
\ifPDFTeX\else
  \usepackage{fontspec}
  \IfFontExistsTF{lmsans10-regular.otf}{\setsansfont{lmsans10-regular.otf}}{\setsansfont{Arial}}
\fi
\usepackage{amsmath,amssymb,amsthm,mathtools}
\ifPDFTeX\else
  \renewcommand{\mathbf}[1]{\text{\normalfont\bfseries #1}}
  \renewcommand{\mathsf}[1]{\text{\normalfont\sffamily #1}}
  \input{ot1lmr.fd}
  \DeclareFontShape{OT1}{lmr}{m}{n}
    {<5-7> rm-lmr6 <7-9.5> rm-lmr8 <9.5-> rm-lmr10}{}
  \input{omslmsy.fd}
  \DeclareFontShape{OMS}{lmsy}{m}{n}
    {<5-7> lmsy6 <7-9.5> lmsy8 <9.5-> lmsy10}{}
\fi
\usepackage[margin=28mm]{geometry}
\usepackage{microtype}
\usepackage{booktabs,array,longtable}
\usepackage[hidelinks]{hyperref}
\numberwithin{equation}{section}
\newtheorem{theorem}{Theorem}[section]
\newtheorem{proposition}[theorem]{Proposition}
\newtheorem{lemma}[theorem]{Lemma}
\newtheorem{corollary}[theorem]{Corollary}
\theoremstyle{definition}

\theoremstyle{remark}
\newtheorem{remark}[theorem]{Remark}
\newcommand{\R}{\mathbb R}
\newcommand{\Om}{\Omega}
\newcommand{\Id}{I}
\newcommand{\tr}{\operatorname{tr}}
\newcommand{\adj}{\operatorname{adj}}
\newcommand{\diam}{\operatorname{diam}}
\newcommand{\dd}{\,\mathrm d}
\newcommand{\dH}{d_{\mathrm H}}
\newcommand{\HS}{\mathrm F}
\DeclareMathOperator{\Lip}{Lip}
\title[Contact-angle obstructions and stability]{Contact-angle obstructions and quantitative stability\texorpdfstring{\\}{} for determinant--trace equations}

\author{Keke Wang}
\address{Keke Wang, Xi'an Jiaotong University, 28 Xianning West Road,
  Beilin District, Xi'an, Shaanxi 710049, China}
\email{kkwang@stu.xjtu.edu.cn}
\author{Rongli Huang}
\address{Rongli Huang, Guangxi Normal University, 15 Yucai Road,
  Qixing District, Guilin, Guangxi 541004, China}
\email{ronglihuangmath@gxnu.edu.cn}

\thanks{The authors were supported by NSFC Grant No.~12661037 and Guangxi Natural Science Foundation Grant Nos.~2026GXNSFDA00640012 and~2026GXNSFFA00640002.}
\date{}
\begin{document}
\begin{abstract}
We determine the sharp volume and boundary-curvature obstructions to
the prescribed contact-angle problem for $\det D^2u+\tau\Delta u=f$
and $K[u]+\tau H[u]=f$, with $\tau\ge0$. Here $K$ is the Gauss--Kronecker
curvature and $H$ is the sum of the principal curvatures of the graph.
The obstructions follow from volume bounds for the images of the gradient
and the normalized gradient. Paraboloids and spherical caps attain the
constants for the two equations, respectively.

For a positive constant source and fixed $\tau>0$, we prove the stability
under positive lower bounds for the contact data and for the boundary
principal curvatures. When the curvature deficit $\delta$ is small,
the Hausdorff distance to each containing tangent ball of radius $R$
is at most $2nR\delta$. The exact intersection volume of two balls
improves its first-order coefficient to $n\omega_n/\omega_{n-1}$.
After vertical normalization, the
solution is $C^1$-close to the model at the rate $\delta^{1/n}$. The
exponent is optimal for both equations. In dimensions $n\ge3$ this
holds at every fixed spherical cap over the unit ball with $0<a<1$.
In dimension two, explicit families rule out a uniform $o(\sqrt\delta)$
modulus. For the curvature equation, a fixed gap between the lower
contact bound and one gives a uniform gradient bound at small deficit. No uniform
stability estimate as $\tau\downarrow0$ is asserted.

We also prove the uniqueness up to constants on connected domains for
nonnegative Hessians when $\tau>0$ and positive definite Hessians on
the closure when $\tau=0$. For $\tau>0$, a convex entire solution of
the Hessian equation whose source vanishes on a hyperplane depends on
one linear coordinate up to an affine function.
\end{abstract}
\maketitle

\section{Introduction and main results}\label{sec:intro}
We study how the interior equation and the prescribed contact angle
restrict the domain of a convex graph. For two determinant--trace
equations, we prove a curvature obstruction and determine how close
the domain and solution must be to the corresponding radial model
near equality. Our boundary results are a priori statements for
classical solutions; the obstructions are necessary conditions for
solvability.

\subsection{Equations and conventions}
Unless otherwise stated, $n\ge2$ and $\Om\subset\R^n$ is a nonempty
bounded open set with $C^2$ boundary and outward unit normal $\nu$.
Every solution is the restriction of a single $C^2$ function defined
on an open neighborhood of $\overline\Om$.

Set
\begin{equation}\label{eq:Wq}
 W(p)=\sqrt{1+|p|^2}.
\end{equation}
We orient the graph by $N=(-Du,1)/W(Du)$ and use the shape operator
$-\mathrm dN$. If $\kappa_i$ are the principal curvatures, then
$K[u]=\prod_i\kappa_i$ and $H[u]=\sum_i\kappa_i$, so $H[u]$ is the
unnormalized mean curvature. We consider
\begin{align}
 \det D^2u+\tau\Delta u&=f \qquad \text{in }\Om,\tag{E}\label{eq:E}\\
 K[u]+\tau H[u]&=f \qquad \text{in }\Om,\tag{G}\label{eq:G}
\end{align}
where $\tau\ge0$. A planar motivation comes from special Lagrangian
geometry and its curvature-phase analogue~\cite{HarveyLawson1982,HarveyLawson2021}.
For $n=2$ and constant $f>0$, choose $\vartheta\in(0,\pi/2]$ by
$\tau=\sqrt f\cot\vartheta$. On the nonnegative branch
$\lambda_1,\lambda_2\ge0$, the phase equation
\[
 \arctan\frac{\lambda_1}{\sqrt f}
 +\arctan\frac{\lambda_2}{\sqrt f}=\vartheta
\]
is equivalent to
\[
 \lambda_1\lambda_2+\tau(\lambda_1+\lambda_2)=f.
\]
The sine addition formula applied to the difference between the
phase sum and $\vartheta$ yields the algebraic relation. Conversely,
the phase sum lies in $[0,\pi)$, so a vanishing sine of this difference
forces the difference to vanish. Taking the $\lambda_i$ to be the Hessian
eigenvalues gives \eqref{eq:E}, in which case the gradient graph of
$u/\sqrt f$ is special Lagrangian. Taking them to be the graph principal
curvatures gives \eqref{eq:G}, a linear Weingarten relation.
The endpoint $\vartheta=\pi/2$ corresponds to $\tau=0$.
This equivalence is two-dimensional. In higher dimensions, the phase
expansion generally contains intermediate elementary symmetric polynomials. Our higher-dimensional operators and
variable-source equations retain the determinant--trace structure.

We impose the contact condition
\begin{equation}\label{eq:contact}
 Du\cdot\nu=\phi W(Du)\qquad\text{on }\partial\Om.
\end{equation}
For the obstruction and stability results, $\Om$ is convex, $\phi$ is
continuous, and some fixed $\phi_0\in(0,1)$ satisfies
\begin{equation}\label{eq:angle}
 \phi(x)\in[\phi_0,1)\qquad(x\in\partial\Om).
\end{equation}
Under our normal convention, $N\cdot(\nu,0)=-\phi$, so the angle
between the two normals is $\pi-\arccos\phi$. Its supplement
$\arccos\phi$ is bounded above by $\arccos\phi_0<\pi/2$.

Define the contact field and the covered-image radius by
\begin{equation}\label{eq:Fr}
 \begin{aligned}
 F&=\begin{cases}
 Du,&\text{for \eqref{eq:E}},\\[2pt]
 Du/W(Du),&\text{for \eqref{eq:G}},
 \end{cases}\\[4pt]
 r_0&=\begin{cases}
 \phi_0/\sqrt{1-\phi_0^2},&\text{for \eqref{eq:E}},\\[2pt]
 \phi_0,&\text{for \eqref{eq:G}}.
 \end{cases}
 \end{aligned}
\end{equation}
We write $DF$ for the Jacobian of $F$ and call $u$ convex if
$D^2u\ge0$ in $\Om$. The boundary principal curvatures are the
eigenvalues of $\mathrm d\nu$ and equal $1/R$ on a sphere of radius $R$.
The radius $r_0$ refers to the image of $F$. We use $R$ and $c$ for
the radius and center of a containing tangent ball.

We write $|\Om|$ for Lebesgue volume, $\omega_n=|B_1(0)|$,
$\dH$ for Hausdorff distance, $|\cdot|_{\HS}$ for the Frobenius
norm, and $\|\cdot\|_{\mathrm{op}}$ for the matrix operator norm.
The letter $C$ denotes an estimate constant. We denote local
radii by $\rho$, area weights by $\eta$, and the model's vertical
shift by $k_c$.

\subsection{The obstruction and quantitative stability}
Ma~\cite{Ma1999} obtained a geometric obstruction for the planar
Monge--Amp\`ere equation. For $\det D^2u=f>0$ with contact data
$0<\phi<1$, Urbas estimated the gradient image in arbitrary dimension
and showed that the minimum boundary principal curvature $\kappa_0$
satisfies~\cite[(6)--(7)]{Urbas2000}
\[
 \kappa_0\min_{\partial\Om}\frac{\phi}{\sqrt{1-\phi^2}}
 \le (\sup_\Om f)^{1/n}.
\]
For $f\equiv f_1$ and $\phi\equiv\cos\gamma$, this reads
$\kappa_0\le f_1^{1/n}\tan\gamma$, with equality for the ball models.
When $\kappa_0>0$, taking $\tau=0$ in \eqref{eq:E}, $R=1/\kappa_0$,
$f_1=\sup_\Om f$, and $\phi_0=\min_{\partial\Om}\phi$ recovers
Urbas's inequality from \eqref{eq:curvature-obstruction}.
Enache~\cite{Enache2014} derived further solvability conditions for
planar constant Gauss curvature by maximum-principle arguments.
Here the contact condition forces $F(\Om)$ to cover a ball of radius
$r_0$. The Jacobian integral then gives a volume obstruction,
and the lower bound for the boundary principal curvatures gives
its curvature counterpart.

\begin{theorem}[Volume and curvature obstructions]\label{thm:obstruction}
Let $\tau\ge0$ and let $\Om$ be convex. Let $u$ be a convex solution of
\eqref{eq:E} or \eqref{eq:G} with boundary data satisfying
\eqref{eq:contact}--\eqref{eq:angle}, and define $F$ and $r_0$ by
\eqref{eq:Fr}. Suppose $f(x)\le f_1$ in $\Om$ for a constant $f_1>0$.
Let $a>0$ be the unique root of
\begin{equation}\label{eq:root}
 a^n+n\tau a=f_1.
\end{equation}
Then
\begin{equation}\label{eq:volume-obstruction}
 \begin{aligned}
 B_{r_0}(0)&\subset F(\Om),\\
 \omega_n r_0^n&\le\int_\Om\det DF\dd x\\
 &\le a^n|\Om|,\\
 |\Om|&\ge\omega_n\left(\frac{r_0}{a}\right)^n.
 \end{aligned}
\end{equation}
If every boundary principal curvature is at least $1/R>0$, then
\begin{equation}\label{eq:curvature-obstruction}
 r_0\le aR.
\end{equation}
The models in Proposition~\ref{prop:models} attain the equality in
the volume bound for $|\Om|$ and in the curvature bound.
\end{theorem}

To study near equality in \eqref{eq:curvature-obstruction}, fix
$a,\tau>0$, take
$f\equiv a^n+n\tau a$, and choose $R>0$ so that every boundary
principal curvature is at least $1/R$. Define the deficit by
\begin{equation}\label{eq:deficit}
 \delta=1-\frac{r_0}{aR}.
\end{equation}
By Theorem~\ref{thm:obstruction}, $\delta\ge0$. For fixed $u,a,R$,
the deficit decreases as the admissible lower bound $\phi_0$ increases.
We use $\phi_0=\min_{\partial\Om}\phi$ in the sharpness constructions,
since this choice gives the smallest deficit. The estimates apply for
any admissible $\phi_0$.

The comparison functions are
\begin{equation}\label{eq:models}
 v_c(x)=\begin{cases}
 \displaystyle\frac a2|x-c|^2,&\text{for \eqref{eq:E}},\\[5pt]
 \displaystyle-\frac1a\sqrt{1-a^2|x-c|^2},&\text{for \eqref{eq:G}}.
 \end{cases}
\end{equation}
For the curvature model we restrict to $a|x-c|<1$. The contact field
of either model is $a(x-c)$, and both the equation and the contact
condition are invariant under vertical translations. We use the
trace bound
\begin{equation}\label{eq:trace-upper}
 T_1=\frac{a^n+n\tau a}{\tau}.
\end{equation}
\begin{theorem}[Stability at every containing tangent ball]\label{thm:stability}
Fix $n\ge2$, $a,\tau>0$, and the positive constants $R_0,R_1$ with
$R_0\le R_1$. Let $\Om$ be convex, and let $u$ be a convex solution
of \eqref{eq:E} or \eqref{eq:G} with source $a^n+n\tau a$ and
boundary data satisfying \eqref{eq:contact}--\eqref{eq:angle}.
Suppose every boundary principal curvature is at least $1/R$,
where
\[
 R\in[R_0,R_1].
\]
Use the contact radius $r_0$ from \eqref{eq:Fr} and the deficit
$\delta$ from \eqref{eq:deficit}. Take the smallness threshold as follows.
\begin{enumerate}
\item For \eqref{eq:E}, set
\[
 \delta_1=\frac1{16n}.
\]
\item For \eqref{eq:G}, fix $\phi_1\in(0,1)$ and assume
$r_0=\phi_0\le\phi_1$. Define
\[
 Q_1=\frac{1+\phi_1}{2}
\]
and set
\begin{equation}\label{eq:smallness}
 \delta_1=\min\left\{
 \frac1{16n},\frac{1-\phi_1}{2aR_1},
 \left(\frac{1-\phi_1}{16n^{1/n}T_1R_1}\right)^n
 \right\}.
\end{equation}
\end{enumerate}
Assume $\delta\in[0,\delta_1]$. For each $x_0\in\partial\Om$, set
$c=x_0-R\nu(x_0)$. Then
\begin{align}
 B_{R(1-2n\delta)}(c)&\subset\Om,\label{eq:domain-stability}\\
 \overline\Om&\subset\overline B_R(c),\notag\\
 \dH(\overline\Om,\overline B_R(c))&\le2nR\delta,\label{eq:hausdorff}\\
 \frac{|B_R(c)\setminus\Om|}{\omega_nR^n}&\le n\delta.\notag
\end{align}
More precisely, put $e=1-|\Om|/(\omega_nR^n)$ and define the
increasing function $L_n:[0,2]\to[0,1]$ by
\begin{equation}\label{eq:lens-profile}
 L_n(s)=\frac{\omega_{n-1}}{\omega_n}
       \int_0^s(1-t^2/4)^{(n-1)/2}\dd t .
\end{equation}
For each of the above centers,
\begin{equation}\label{eq:lens-stability}
 \frac{\dH(\overline\Om,\overline B_R(c))}{R}
 \le L_n^{-1}(e)\le L_n^{-1}\bigl(1-(1-\delta)^n\bigr).
\end{equation}
The last upper bound is $(n\omega_n/\omega_{n-1})\delta+O_n(\delta^2)$
as $\delta\downarrow0$.

In the curvature case,
\begin{align*}
 \|F\|_{L^\infty(\overline\Om)}&\le Q_1,\\
 aR&\le Q_1.
\end{align*}
In particular, no independent gradient bound is needed, and the
curvature model is smooth on a neighborhood of $\overline\Om$.

The inner-ball inclusion implies $c\in\Om$. For the model
$v_c$ in \eqref{eq:models}, set $k_c=u(c)-v_c(c)$. There is a constant
$C$ such that
\begin{equation}\label{eq:C1}
 \max\left\{
 \frac{\|u-v_c-k_c\|_{L^\infty(\overline\Om)}}{R},
 \|Du-Dv_c\|_{L^\infty(\overline\Om)}
 \right\}\le C\delta^{1/n}.
\end{equation}
The constant depends only on $n,a,\tau,R_0,R_1$ in the Hessian
case and additionally on $\phi_1$ in the curvature case.
\end{theorem}

The choice of $k_c$ in \eqref{eq:C1} matches $u$ and $v_c+k_c$ at $c$.
The proof derives the volume, energy, and affine approximation estimates
from the same hypotheses. In the Hessian case the
estimate constant does not require a fixed upper bound for $\phi$,
though $\phi<1$ still holds pointwise. In the curvature case,
Proposition~\ref{prop:automatic-gradient} derives the gradient bound
from $r_0\le\phi_1<1$ and the small deficit. With the choice
$\phi_0=\min_{\partial\Om}\phi$, the gap can be checked at a single
boundary point. The estimate then bounds $|F|$, and hence $\phi$,
at every boundary point. Spherical caps with $r_0\uparrow1$ can have
unbounded gradients even at zero deficit. The stability constants
are for fixed $\tau>0$; no uniform bound as $\tau\downarrow0$ is
asserted.

The exponent $1/n$ is optimal for both equations in every dimension
$n\ge2$. On a fixed ball, the actual solutions in
Proposition~\ref{prop:sharp-power} rule out every larger exponent
with fixed equation and geometric parameters. In dimensions $n\ge3$ the curvature construction works for
each prescribed $a\in(0,1)$, with constants depending on the cap. In dimension two, the explicit families in
Proposition~\ref{prop:planar-sharpness} further rule out any uniform
$o(\sqrt\delta)$ modulus. The higher-dimensional result concerns the
power alone. Lemma~\ref{lem:volumegeometry} gives the optimal
coefficient for the Hausdorff estimate over the full range of volume deficits.
The uniqueness holds without convexity of the domain. For $\tau>0$,
the trace term permits nonnegative Hessians.

\begin{theorem}[Nonlinear uniqueness]\label{thm:uniqueness}
Let $n\ge1$, $\tau\ge0$, and let $\Om$ be a nonempty bounded
connected open set with $C^2$ boundary. Suppose that
\[
 \begin{aligned}
 D^2u(x)&\ge0\qquad(x\in\overline\Om),\\
 D^2v(x)&\ge0\qquad(x\in\overline\Om).
 \end{aligned}
\]
If $\tau=0$, assume in addition that both Hessians are positive definite
on $\overline\Om$. Suppose $u$ and $v$ solve the same equation,
\eqref{eq:E} or \eqref{eq:G}, with the same source $f$, and satisfy
\eqref{eq:contact} with the same continuous datum $\phi$, where
$0\le\phi<1$. Then $u-v$ is constant on $\overline\Om$.
\end{theorem}

\subsection{Related work}
The boundary operator in \eqref{eq:contact} is familiar from
classical capillarity theory. Spruck~\cite{Spruck1975} and Simon and
Spruck~\cite{SimonSpruck1976} studied prescribed-angle graphs in
the planar and higher-dimensional settings, respectively;
Gerhardt~\cite{Gerhardt1975} treated the fixed-volume problem.
Lieberman developed a solvability framework for nonlinear oblique
problems~\cite{Lieberman1982} and capillary gradient
estimates~\cite{Lieberman1988,Lieberman2020}. Further gradient
estimates for mean-curvature equations with Neumann data were obtained
by Ma and Xu~\cite{MaXu2016}. Zhou~\cite{Zhou2018} studied long-time
existence and convergence for graphical mean-curvature-type flows
with prescribed contact angle in product manifolds.

Cui and Yip~\cite{CuiYip2025} obtained uniform gradient estimates
and convergence to vertically translating solutions for anisotropic
graphical mean-curvature flows over strictly convex planar domains,
under structural assumptions on the anisotropy and quantitative
control of the variation of the contact angle. Their work in arbitrary
dimensions~\cite{CuiYip2026} also treats Neumann conditions.
Their higher-dimensional contact-angle estimates require quantitative
closeness to isotropy and a contact angle close to a right angle,
with small derivatives.

For fully nonlinear equations, Lions, Trudinger, and
Urbas~\cite{LTU1986}, Urbas~\cite{Urbas1995}, and Ma and
Qiu~\cite{MaQiu2019} developed Neumann and oblique boundary theories
for Monge--Amp\`ere and Hessian equations. Prescribed-angle gradient
estimates were obtained by Wang~\cite{Wang2022} for $k$-Hessian
equations and by Deng and Ma~\cite{DengMa2023} for graph-curvature
equations. These results concern different operators or boundary
hypotheses. The models and perturbations in Section~\ref{sec:models} exhibit
both the radial models and solutions distinct from them.

At the operator level, the symmetric formulation in
Lemma~\ref{lem:shape} gives the common operator
$\sigma_n(A)+\tau\sigma_1(A)$, where $\sigma_j(A)$ is the unnormalized
$j$th elementary symmetric polynomial of the eigenvalues of $A$,
with $\sigma_0=1$. It is the specialization $k=n$,
$\alpha_1=\tau$, and $\alpha_j=0$ for $2\le j\le n-1$ of
the mixed family in equation~(1.2) of Guan and
Zhang~\cite{GuanZhang2021}. For \eqref{eq:E} with a constant positive
source and $\tau>0$, division by $\tau$ gives the determinant--trace
Hessian form displayed on page~868 of that work. In complex geometry,
Jacob and Yau~\cite{JacobYau2017} and Han and Jin~\cite{HanJin2021}
studied operators defined by complex curvature phases.

Quantitative symmetry for overdetermined problems provides another
context for the stability question. Brandolini, Nitsch, Salani,
and Trombetti~\cite{BNST2009} treated a Monge--Amp\`ere Dirichlet
problem; Gavitone, Masiello, Paoli, and Poggesi~\cite{GMPP2025}
studied Hessian operators and higher-order mean curvatures.
Feldman~\cite{Feldman2018} connected Serrin stability to the energy
dissipation of a contact-angle evolution. Our deficit measures how
closely a solution of a nonlinear oblique problem approaches the
boundary-curvature obstruction.

\subsection{Further rigidity and ideas of the proof}
For an entire convex $C^2$ solution of \eqref{eq:E} with $\tau>0$,
vanishing of the source on a complete hyperplane forces the Hessian
to vanish there. Theorem~\ref{thm:entire-hyperplane} shows that this
forces dependence on one linear coordinate up to an affine function,
in every dimension $n\ge2$ and without a growth condition at
infinity. Corollary~\ref{cor:entire-source} classifies such solutions
for continuous nonnegative one-coordinate sources that vanish
somewhere, including $|x_1|^\alpha$ for $\alpha>0$.

Jin and Xiong~\cite{JinXiong2014} classified planar convex entire
Alexandrov solutions of the different degenerate equation
$\det D^2u=|x_1|^\alpha$ for $\alpha>-1$.
For $\tau>0$, the planar constant-source case of our equation reduces
to J\"orgens' theorem. The capillary Liouville results of Wang, Wei,
and Zhang~\cite{WangWeiZhang2026} and Wang, Wei, Xia, and
Zhang~\cite{WangWeiXiaZhang2026} concern half-space minimal graphs
with capillary or free-boundary conditions.

For uniqueness the trace term supplies the coercive contribution in
the interior energies of Section~\ref{sec:unique}. For stability the
symmetric tensor $A$ of Lemma~\ref{lem:shape} links the geometry to the
interior equation. The rolling theorem supplies the containing
tangent balls, and the volume deficit controls the distance to each
ball. The determinant--trace equation bounds the energy of
$A-a\Id$ by the same deficit. For $n\ge3$, an averaged segment estimate
turns derivative energy into a uniform bound for the centered
contact field. In dimension two the segment estimate is critical.
A controlled $C^{1,1}$ extension of the scalar potential and a
weak-$L^2$ Neumann estimate give the rate $\sqrt\delta$ without a
logarithmic loss. Controlling the constant part of the contact field
then gives the gradient estimate and, after normalization at $c$,
the height estimate.

Section~\ref{sec:graph} gives the graph and contact identities.
Sections~\ref{sec:images}--\ref{sec:rolling} establish the obstruction,
uniqueness, and containing-ball geometry. Sections~\ref{sec:tensor}
and~\ref{sec:C1} prove the energy and stability estimates.
Section~\ref{sec:models} treats the radial profiles and sharpness;
Section~\ref{sec:entire} treats entire solutions.
Appendix~\ref{sec:formal} describes the accompanying verification.

\section{Graph identities and contact data}\label{sec:graph}
\begin{lemma}[A symmetric representation of $DF$]\label{lem:shape}
Let $F$ be given by \eqref{eq:Fr}. Define
\begin{equation}\label{eq:B}
 B(p)=D_p\left(\frac p{W(p)}\right),
\end{equation}
and
\begin{equation}\label{eq:tensorfield}
 A=\begin{cases}
 D^2u,&\text{for \eqref{eq:E}},\\
 B(Du)^{1/2}D^2uB(Du)^{1/2},&\text{for \eqref{eq:G}}.
 \end{cases}
\end{equation}
The matrix $B(p)$ is symmetric positive definite. The matrix $A$
is symmetric and is positive semidefinite whenever $D^2u\ge0$.
For both equations, there holds
\begin{equation}\label{eq:similarity}
 \begin{aligned}
 \det DF&=\det A,\\
 \tr DF&=\tr A.
 \end{aligned}
\end{equation}
For \eqref{eq:G}, the matrices $DF$ and $A$ are similar and their
eigenvalues are the principal curvatures of the graph. Moreover,
\begin{equation}\label{eq:Kformula}
 \begin{aligned}
 K[u]&=\frac{\det D^2u}{W(Du)^{n+2}},\\
 H[u]&=\operatorname{div}\left(\frac{Du}{W(Du)}\right),\\
 |DF-a\Id|_{\HS}&\le W(Du)|A-a\Id|_{\HS}\qquad(a\in\R).
 \end{aligned}
\end{equation}
Consequently, either equation is equivalent to
\begin{equation}\label{eq:unified-pde}
 \det A+\tau\tr A=f.
\end{equation}
\end{lemma}
\begin{proof}
The quotient rule gives
\[
 B(p)=W(p)^{-1}\Id-W(p)^{-3}p\otimes p.
\]
For $p\ne0$, the eigenvalue in the direction of $p$ is $W(p)^{-3}$
and the eigenvalue on $p^\perp$ is $W(p)^{-1}$. Since $B(0)=\Id$,
we have $B(p)>0$ and $\det B(p)=W(p)^{-(n+2)}$ for all $p$.
The congruence defining $A$ in the curvature case preserves symmetry
and positive semidefiniteness. For \eqref{eq:E} we have $A=DF$,
while the chain rule for \eqref{eq:G} gives
\begin{equation}\label{eq:shape-similarity}
 \begin{aligned}
 DF&=B(Du)D^2u,\\
 B(Du)^{-1/2}DFB(Du)^{1/2}&=A.
 \end{aligned}
\end{equation}
Hence \eqref{eq:similarity} holds. For the graph immersion $\iota(x)=(x,u(x))$, direct differentiation of $N$ gives
\[
 -\mathrm dN[h]=\mathrm d\iota[DFh].
\]
Thus $DF$ represents the shape operator in the coordinates of the
graph. Its determinant and trace are $K[u]$ and $H[u]$, respectively.
The first identity in \eqref{eq:shape-similarity} gives the stated
determinant formula, and the trace is the divergence of $F$. Finally,
\[
 DF-a\Id=B(Du)^{1/2}(A-a\Id)B(Du)^{-1/2}.
\]
The product of the operator norms of $B(Du)^{1/2}$ and
$B(Du)^{-1/2}$ is at most $W(Du)$. The Frobenius norm inequality for this
product gives the last estimate in \eqref{eq:Kformula}. The
determinant and trace identities give \eqref{eq:unified-pde}.
\end{proof}

\begin{lemma}[Outward lower bounds]\label{lem:contact}
Assume \eqref{eq:contact}--\eqref{eq:angle}. Then the field in \eqref{eq:Fr} satisfies
\begin{equation}\label{eq:outward}
 F\cdot\nu\ge r_0\quad\text{on }\partial\Om.
\end{equation}
The tangential gradient $D_Tu=Du-(Du\cdot\nu)\nu$ satisfies
\begin{equation}\label{eq:contact-ratio}
 Du\cdot\nu=\frac{\phi}{\sqrt{1-\phi^2}}\sqrt{1+|D_Tu|^2}.
\end{equation}
In the curvature case, $F\cdot\nu=\phi$ exactly.
\end{lemma}
\begin{proof}
By \eqref{eq:contact}, the normal derivative $Du\cdot\nu$ is
nonnegative. Squaring the contact condition and decomposing $Du$
into its normal and tangential parts gives
\[
 (1-\phi^2)(Du\cdot\nu)^2=\phi^2(1+|D_Tu|^2).
\]
Taking the nonnegative square root gives \eqref{eq:contact-ratio}.
For \eqref{eq:E}, the bound follows from $\phi\ge\phi_0$ and the
monotonicity of $s/\sqrt{1-s^2}$ on $[0,1)$. For \eqref{eq:G},
division by $W(Du)$ gives $F\cdot\nu=\phi\ge\phi_0$.
\end{proof}

\section{Covered images and the obstruction}\label{sec:images}
A lower bound on the outward component of a continuous map gives
a ball in its image. The area formula turns this inclusion into a
weighted integral bound \cite[Chapter~3]{EvansGariepy2015}.

\begin{lemma}[Outward maps cover a ball]\label{lem:cover}
Let $\Om$ be a nonempty bounded open convex set with $C^2$ boundary, and let $F:\overline\Om\to\R^n$ be continuous. If \eqref{eq:outward} holds for $r_0>0$, then $B_{r_0}(0)\subset F(\Om)$. If $F$ is $C^1$ near $\overline\Om$, then for every nonnegative Borel weight $\eta:\R^n\to[0,\infty]$,
\begin{equation}\label{eq:weighted-area}
 \int_{B_{r_0}(0)}\eta(y)\dd y
 \le\int_\Om\eta(F(x))|\det DF(x)|\dd x.
\end{equation}
Here the integrals may take the value $+\infty$, with $0\cdot\infty=0$.
\end{lemma}
\begin{proof}
For $x\in\overline\Om$, the normal cone consists of the vectors
$v$ such that $v\cdot(z-x)\le0$ for every $z\in\overline\Om$.
It is $\{0\}$ in the interior. At a boundary point, testing
along boundary curves gives $v\perp T_x\partial\Om$, and testing
along an inward segment gives $v\cdot\nu(x)\ge0$. Hence every vector
in the normal cone satisfies
\begin{equation}\label{eq:normalcone}
 F(x)\cdot v\ge r_0|v|.
\end{equation}
Fix $|y|<r_0$. The metric projection $P$ onto $\overline\Om$ is continuous and satisfies
$(z-P(z))\cdot(\xi-P(z))\le0$ for $\xi\in\overline\Om$.
By Brouwer's theorem, the continuous map
$x\mapsto P(x+y-F(x))$ of $\overline\Om$ into itself has a fixed
point $x$. The projection inequality puts $v=y-F(x)$ in the
normal cone at $x$. If $v\ne0$, \eqref{eq:normalcone} gives
\[
 |v|^2\le(|y|-r_0)|v|,
\]
which is impossible. Thus $F(x)=y$. At a boundary point this
would contradict \eqref{eq:outward}, since $y\cdot\nu\le|y|<r_0$.
It follows that $y\in F(\Om)$.

If $F$ is $C^1$ near $\overline\Om$, segment integration gives a
Lipschitz bound on $\overline\Om$. For a Borel set $A\subset\R^n$,
the covering gives
\[
 A\cap B_{r_0}(0)\subset F(\Om\cap F^{-1}(A)).
\]
The area formula bounds the volume of this image by the integral of
$|\det DF|$ on $\Om\cap F^{-1}(A)$. Integrating the weight $\eta$
against the resulting inequality of measures proves
\eqref{eq:weighted-area}.
\end{proof}

\begin{lemma}[Determinant and trace bounds]\label{lem:root}
Let $A$ be a symmetric positive semidefinite $n\times n$ matrix, and let $\tau\ge0$ and $a>0$. If
\[
 \det A+\tau\tr A\le a^n+n\tau a,
\]
then $0\le\det A\le a^n$. If $\tau>0$ and equality holds in the displayed hypothesis, then
\begin{equation}\label{eq:tracegap}
 \begin{aligned}
 \tr A-na&=\frac{a^n-\det A}{\tau}\\
 &\ge0,\\
 \tr A&\le\frac{a^n+n\tau a}{\tau}.
 \end{aligned}
\end{equation}
\end{lemma}
\begin{proof}
The arithmetic--geometric mean inequality gives $\tr A\ge n(\det A)^{1/n}$. Therefore
\[
 \det A+n\tau(\det A)^{1/n}\le a^n+n\tau a.
\]
The function $s\mapsto s^n+n\tau s$ is strictly increasing on $[0,\infty)$, including when $\tau=0$, so $\det A\le a^n$. When equality holds in the hypothesis and $\tau>0$, rearrangement gives \eqref{eq:tracegap}.
\end{proof}

\begin{proof}[Proof of Theorem~\ref{thm:obstruction}]
The function $s\mapsto s^n+n\tau s$ is continuous, strictly increasing from zero to infinity on $[0,\infty)$, so \eqref{eq:root} has a unique positive root. Lemmas~\ref{lem:shape} and \ref{lem:root} give $\det DF=\det A\in[0,a^n]$, and Lemma~\ref{lem:contact} gives $F\cdot\nu\ge r_0$. Lemma~\ref{lem:cover} with $\eta=1$ now yields
\[
 \begin{aligned}
 \omega_nr_0^n&\le\int_\Om\det DF\dd x,\\
 \int_\Om\det DF\dd x&\le a^n|\Om|.
 \end{aligned}
\]
The same application of Lemma~\ref{lem:cover} gives the image inclusion.
The volume bound follows by comparing the two inequalities. Under the
curvature hypothesis, Lemma~\ref{lem:rolling} also gives
$|\Om|\le\omega_nR^n$, hence $r_0\le aR$.
\end{proof}

\subsection{A planar extension without convexity of the solution}
\begin{proposition}[Shifted planar obstruction]\label{prop:shifted}
Let $n=2$ and $\tau\ge0$, and let $\Om$ be a nonempty bounded convex domain with $C^2$ boundary. Suppose that $u$ solves either \eqref{eq:E} or \eqref{eq:G} and satisfies \eqref{eq:contact}--\eqref{eq:angle}. Assume that $f+\tau^2\ge0$ in $\Om$. For any $B_\rho(z)\subset\Om$ with $\rho>0$, then
\begin{equation}\label{eq:shifted}
 \pi(r_0+\tau \rho)^2\le\int_\Om(f+\tau^2)\dd x.
\end{equation}
If all boundary principal curvatures are at least $1/R>0$ and $f\le f_1$, then
\begin{equation}\label{eq:shifted-curv}
 r_0+\tau \rho\le R\sqrt{f_1+\tau^2}.
\end{equation}
\end{proposition}
\begin{proof}
At $x\in\partial\Om$, test the supporting-plane inequality with
$z+s\nu(x)\in B_\rho(z)$ and let $s\uparrow\rho$. This gives
$(x-z)\cdot\nu(x)\ge\rho$, so the map $F+\tau(\,\cdot-z)$ has
outward component at least $r_0+\tau\rho$. In dimension two,
\[
 \det(L+\tau\Id)=\det L+\tau\tr L+\tau^2.
\]
Applying the identity to $L=DF$ and using Lemma~\ref{lem:shape}, we obtain
\[
 \det D\bigl(F+\tau(\,\cdot-z)\bigr)=f+\tau^2.
\]
The determinant is nonnegative by hypothesis, so
Lemma~\ref{lem:cover} yields \eqref{eq:shifted}. With the additional
curvature and source bounds, the right-hand side of \eqref{eq:shifted}
is at most $\pi R^2(f_1+\tau^2)$ by Lemma~\ref{lem:rolling}.
Taking square roots gives \eqref{eq:shifted-curv}.
\end{proof}

\section{Variational structure and nonlinear uniqueness}\label{sec:unique}
\subsection{Interior energies and coercivity}
The trace term gives a coercive contribution to the second variation.
For $\tau>0$, this contribution gives the ellipticity needed for
uniqueness under the assumption $D^2u\ge0$. Write the interior operators as
\[
 \begin{aligned}
 \mathcal P_E(p,X)&=\det X+\tau\tr X,\\
 \mathcal P_G(p,X)&=W(p)^{-(n+2)}\det X+\tau\tr(B(p)X).
 \end{aligned}
\]
Fix $f\in C(\overline\Om)$, and let $\Sigma_u$ be the graph of $u$.
In a surface integral, $\sigma_k$ is evaluated on the principal
curvatures of the surface. Thus $\sigma_0=1$, $\sigma_1=H$, and
$\sigma_n=K$. Define
\begin{equation}\label{eq:interior-energies}
 \begin{aligned}
 \mathcal E_E[u]&=-\frac1{n+1}\int_\Om u\det D^2u\dd x
       +\frac\tau2\int_\Om|Du|^2\dd x+\int_\Om fu\dd x,\\
 \mathcal E_G[u]&=\frac1n\int_{\Sigma_u}\sigma_{n-1}\dd S
       +\tau\int_{\Sigma_u}\dd S+\int_\Om fu\dd x.
 \end{aligned}
\end{equation}
The first functional combines a Hessian energy with the Dirichlet
energy \cite{ChouWang2001}. The curvature contribution to the second
is a total-curvature functional \cite{Reilly1973}. For $n=2$ it is
$\frac12\int_{\Sigma_u}H\dd S$.

For $\psi\in C_c^\infty(\Om)$ and the corresponding operator
$\mathcal P$, both energies satisfy
\begin{equation}\label{eq:interior-first-variation}
 \mathcal E^{\prime}[u](\psi)
 =\int_\Om\bigl(f-\mathcal P(Du,D^2u)\bigr)\psi\dd x.
\end{equation}
The Hessian cofactor is divergence free, and its contraction with
$D^2u$ is $n\det D^2u$. Two integrations by parts give
\[
 \left.\frac{\mathrm d}{\mathrm dt}\right|_{t=0}
 \int_\Om(u+t\psi)\det D^2(u+t\psi)\dd x
 =(n+1)\int_\Om\psi\det D^2u\dd x.
\]
For the graph variation, the normal speed is $\psi/W$ and
$\dd S=W\dd x$. With the convention $-\mathrm dN$,
Reilly's formula gives
\[
 \left.\frac{\mathrm d}{\mathrm dt}\right|_{t=0}
 \int_{\Sigma_{u+t\psi}}\sigma_{n-1}\dd S
 =-n\int_\Om K[u]\psi\dd x.
\]
In graph coordinates this formula follows from the polynomial
$W\det(\Id-sDF)$, whose coefficient of $s^{n-1}$ is
$(-1)^{n-1}W\sigma_{n-1}(DF)$. For smooth $u$, write $F=Du/W$,
$B=B(Du)$, $J=DF=BD^2u$, $M_s=\Id-sJ$, and $C_s=\adj M_s$.
Along $u+t\psi$, at $t=0$ we have
$\partial_tW=F\cdot D\psi$ and $\partial_tF=B(Du)D\psi$. Since
$M_s=D(x-sF)$, the columns of $C_s$ are divergence free by the
Piola identity. Moreover, $M_sB=BM_s^{\mathsf T}$ and $B$ is
invertible, so taking adjugates gives $C_sB=BC_s^{\mathsf T}$.
Using $DW=D^2u\,F$ and $C_sM_s=(\det M_s)\Id$, differentiation
of the determinant gives
\[
 \left.\partial_t\big[W\det M_s\big]\right|_{t=0}
 =\operatorname{div}\big(\psi C_sF-sW C_sB D\psi\big)
   -\psi\tr(C_sJ).
\]
The flux has compact support in $\Om$, and $-\tr(C_sJ)$ is
$\partial_s\det M_s$. After integration, the coefficient of
$s^{n-1}$ on the left is $(-1)^{n-1}$ times the total-curvature
variation. On the right it is $n(-1)^n\int_\Om\psi K[u]\dd x$,
which gives the displayed formula.
The first variation of the area is $-\int_\Om H[u]\psi\dd x$.
These identities prove \eqref{eq:interior-first-variation}.

The linearization, interpreted distributionally when $u$ is only
$C^2$, and the second variation take the common form
\begin{align}
 \mathcal P'[u]\psi
 &=\operatorname{div}\bigl(\mathcal P_X(Du,D^2u)D\psi\bigr),
       \label{eq:variational-linearization}\\
 \mathcal E^{\prime\prime}[u](\psi,\psi)
 &=\int_\Om\mathcal P_X(Du,D^2u)D\psi\cdot D\psi\dd x,
       \label{eq:interior-second-variation}
\end{align}
where
\begin{equation}\label{eq:variational-coefficients}
 \begin{aligned}
 (\mathcal P_E)_X(p,X)&=\adj X+\tau\Id,\\
 (\mathcal P_G)_X(p,X)&=W(p)^{-(n+2)}\adj X+\tau B(p).
 \end{aligned}
\end{equation}
For smooth $u$ in \eqref{eq:G}, the divergence of $W^{-(n+2)}\adj D^2u$ is
$-(n+2)W^{-(n+4)}\det D^2u\,Du$, precisely the gradient term
in the linearization of $K$. The mean-curvature term follows by
differentiating $Du/W$. This accounts for the full dependence on $Du$ in
\eqref{eq:variational-linearization}. Differentiating
\eqref{eq:interior-first-variation} along $u+t\psi$ and integrating
by parts gives \eqref{eq:interior-second-variation}.

To justify these identities for $C^2$ functions, approximate $u$ by
smooth functions in $C^2$ on $\overline\Om$, using mollification in its
neighborhood. In graph coordinates the total-curvature integrand is
$W(p)\sigma_{n-1}(B(p)X)$, where $(p,X)=(Du,D^2u)$ and $\sigma_{n-1}$
is a polynomial in the matrix entries. Thus the energy integrands
and their first two $t$-derivatives along $u+t\psi$ converge uniformly
under this approximation. For the divergence identity, both
$\mathcal P'[u]\psi$ and its flux $\mathcal P_X(Du,D^2u)D\psi$ are
continuous functions of these derivatives; their uniform convergence
allows passage to the limit after testing against compactly supported
smooth functions.

If $D^2u\ge0$ and $\tau>0$, \eqref{eq:interior-second-variation} implies
\begin{equation}\label{eq:interior-coercivity}
 \mathcal E^{\prime\prime}[u](\psi,\psi)
 \ge\begin{cases}
 \displaystyle\tau\int_\Om|D\psi|^2\dd x,&\text{for \eqref{eq:E}},\\[3pt]
 \displaystyle\tau(1+M_1^2)^{-3/2}\int_\Om|D\psi|^2\dd x,
       &\text{for \eqref{eq:G}},
 \end{cases}
\end{equation}
where $\|Du\|_{L^\infty(\overline\Om)}\le M_1$ in the curvature case.
The variations in these identities are compactly supported. Boundary
variations produce additional terms, which in general persist when
$u$ has a nonzero fixed Dirichlet trace and $\psi=0$ on $\partial\Om$.
For uniqueness, we use the ellipticity of the interior linearization
together with the oblique boundary condition \eqref{eq:contact}.

\subsection{Uniqueness with nonnegative Hessians}
\begin{proof}[Proof of Theorem~\ref{thm:uniqueness}]
Put $w=u-v$, $p_t=Dv+tDw$, and $X_t=D^2v+tD^2w$.
Then $X_t\ge0$ on $\overline\Om\times[0,1]$. Set
\[
 M_1=\max\{\|Du\|_{L^\infty(\overline\Om)},
             \|Dv\|_{L^\infty(\overline\Om)}\}.
\]
The pairs $(p_t(x),X_t(x))$ range in a compact set as
$(x,t)$ varies over $\overline\Om\times[0,1]$. If $\tau>0$,
the positive semidefiniteness
of $\adj X_t$ and \eqref{eq:variational-coefficients} give, for either
operator,
\[
 \mathcal P_X(p_t,X_t)\ge\tau(1+M_1^2)^{-3/2}\Id.
\]
If $\tau=0$, the assumed positive definiteness and compactness give
$X_t\ge\mu_0\Id$ for some $\mu_0>0$. In that case, both operators satisfy
\[
 \mathcal P_X(p_t,X_t)
 \ge\mu_0^{n-1}(1+M_1^2)^{-(n+2)/2}\Id.
\]
Subtract the interior equations and integrate their linearization
along $(p_t,X_t)$ to obtain
\begin{equation}\label{eq:linearized}
 \begin{aligned}
 \mathcal Lw&=\mathsf a^{ij}w_{ij}+\mathsf b\cdot Dw,\\
 \mathcal Lw&=0\qquad\text{in }\Om,
 \end{aligned}
\end{equation}
where
\[
 \begin{aligned}
 \mathsf a^{ij}(x)&=\int_0^1\mathcal P_{X_{ij}}(p_t,X_t)\dd t,\\
 \mathsf b(x)&=\int_0^1\mathcal P_p(p_t,X_t)\dd t.
 \end{aligned}
\]
The coefficient matrix is continuous and uniformly elliptic up to
the boundary by the preceding bounds and compactness. The drift is
bounded, and it vanishes for \eqref{eq:E}.

Subtracting the contact conditions and rationalizing the square roots gives
\begin{equation}\label{eq:beta}
 \begin{aligned}
 \beta\cdot Dw&=0\quad\text{on }\partial\Om,\\
 \beta&=\nu-\phi\frac{Du+Dv}{W(Du)+W(Dv)}.
 \end{aligned}
\end{equation}
The same contact conditions give $(Du+Dv)\cdot\nu=\phi(W(Du)+W(Dv))$, hence
\[
 \beta\cdot\nu=1-\phi^2.
\]
Continuity and $\phi<1$ make this operator uniformly outward oblique.

If $w$ is nonconstant, the strong maximum principle places a maximum
point $x_0$ on $\partial\Om$. The $C^2$ boundary gives an interior tangent
ball at $x_0$, so the Hopf boundary lemma yields
\begin{equation}\label{eq:hopf-detailed}
 D_\nu w(x_0)>0.
\end{equation}
Both principles apply to \eqref{eq:linearized}
\cite[Chapter~3]{GilbargTrudinger2001}. At a boundary maximum
the tangential derivatives vanish, so
$Dw(x_0)=D_\nu w(x_0)\nu(x_0)$. Now $\beta(x_0)\cdot Dw(x_0)>0$,
contradicting \eqref{eq:beta}. Thus $w$ is constant.
\end{proof}

\section{Containing tangent balls and quantitative geometry}\label{sec:rolling}
We use the rolling theorem for the outward normal convention fixed
in Section~\ref{sec:intro}. See also \cite{Drach2026}.

\begin{lemma}[Containing tangent balls]\label{lem:rolling}
Let $\Om$ be nonempty, bounded, open, and convex, with $C^2$ boundary. Suppose every boundary principal curvature is at least $1/R>0$. For every $x_0\in\partial\Om$, set $c=x_0-R\nu(x_0)$. Then
\begin{equation}\label{eq:rolling}
 \overline\Om\subset\overline B_R(c).
\end{equation}
\end{lemma}
\begin{proof}
For each $\xi\in S^{n-1}$, compactness gives a point $X(\xi)$
maximizing $x\cdot\xi$ on $\overline\Om$. Two such points would
give a boundary segment with constant normal $\xi$, contradicting
the positive curvature bound. The Gauss map is therefore bijective.
In boundary coordinates $x_n=g(x')$ with outward normal $e_n$ at the
origin, its differential there is $-D^2g$. In particular, it is
self-adjoint and positive definite. The inverse function theorem
gives a global $C^1$ inverse $X$, with
\begin{equation}\label{eq:inverse-normal-bound}
 \begin{aligned}
 DX(\xi)&>0,\\
 DX(\xi)&\le R\Id\quad\text{on }\xi^\perp.
 \end{aligned}
\end{equation}
Let $h(\xi)=X(\xi)\cdot\xi$ be the support function.
Since $DX(\xi)$ takes values in $\xi^\perp$, differentiation gives
$\nabla_Sh=X-h\xi$. Thus $h\in C^2$, and the tangential derivative
of this identity gives
\begin{equation}\label{eq:support-radius-matrix}
 DX=\nabla_S^2h+h\Id.
\end{equation}
Fix $\xi_0=\nu(x_0)$ and $c=x_0-R\xi_0$. Along a unit-speed great circle $\gamma$ from $\xi_0$, set $v(t)=R+c\cdot\gamma(t)-h(\gamma(t))$. Equations \eqref{eq:inverse-normal-bound}--\eqref{eq:support-radius-matrix} give
\[
 v''+v\ge0.
\]
Also $v(0)=v'(0)=0$, so
\[
 v(t)=\int_0^t\sin(t-s)(v''(s)+v(s))\dd s.
\]
The kernel is nonnegative for $0\le s\le t\le\pi$. Every
$\xi\in S^{n-1}$ lies on such an arc from $\xi_0$, hence
$h(\xi)\le c\cdot\xi+R$. Comparison of support functions gives
\eqref{eq:rolling}.
\end{proof}

\begin{lemma}[Hausdorff distance from the volume deficit]\label{lem:volumegeometry}
Under the hypotheses of Lemma~\ref{lem:rolling}, fix a boundary point $x_0$.
Set $c=x_0-R\nu(x_0)$ and define
\[
 e=1-\frac{|\Om|}{\omega_nR^n}.
\]
Then
\begin{equation}\label{eq:geometrye}
 \dH(\overline\Om,\overline B_R(c))\le2Re.
\end{equation}
In fact, writing $s_e=L_n^{-1}(e)$ with $L_n$ from
\eqref{eq:lens-profile}, one has
\[
 \dH(\overline\Om,\overline B_R(c))\le R s_e,\qquad s_e\le2e.
\]
If $s_e<1$, then $B_{R(1-s_e)}(c)\subset\Om$. In particular this
contains $B_{R(1-2e)}(c)$ whenever $e<1/2$.
In every dimension $n\ge2$, the coefficient $2$ in \eqref{eq:geometrye}
is optimal over the full range $0\le e<1$.
\end{lemma}
\begin{proof}
Let $v$ have length $0<d\le2R$ and put $\xi=v/d$.
For $z\in\xi^\perp$, the line $z+\R\xi$ cuts $B_R(0)$ in an interval
of length $L(z)\le2R$, with $L(z)=0$ when the line misses the ball.
Translation by $v$ shifts this interval by $d$ along the same line.
The length lost from the first interval is $\min\{d,L(z)\}$.
Since both $d$ and $L(z)$ are at most $2R$, this length is at least
$dL(z)/(2R)$. Integrating over $\xi^\perp$ gives
\begin{equation}\label{eq:ballloss}
 |B_R(0)\setminus B_R(v)|
 \ge\frac d{2R}|B_R(0)|=\frac d{2R}\omega_nR^n.
\end{equation}
The estimate also holds for $d=0$. For the exact loss, slice perpendicular
to $v$. Reflection across the bisector of the centers splits the overlap
into two congruent caps. In the ball centered at zero one such cap runs
from axial coordinate $d/2$ to $R$. Thus the volume lost equals the
volume of the central slab with axial coordinates between $-d/2$ and
$d/2$. Its cross section at $t$ has measure
$\omega_{n-1}(R^2-t^2)^{(n-1)/2}$. Integration gives
\[
 \frac{|B_R(0)\setminus B_R(v)|}{\omega_nR^n}=L_n(d/R).
\]
This formula includes $d=0$ and $d=2R$. The integrand in
\eqref{eq:lens-profile} is positive on $[0,2)$, so $L_n$ is a strictly
increasing bijection onto $[0,1]$. The chord estimate
\eqref{eq:ballloss} gives $L_n(s)\ge s/2$ throughout $[0,2]$.

For each $\xi\in S^{n-1}$, Lemma~\ref{lem:rolling} puts
$\overline\Om$ in the closed balls of radius $R$ centered at $c$
and $X(\xi)-R\xi$. These balls intersect, so their centers are at
distance at most $2R$. The first ball has volume at most
$e\omega_nR^n$ outside the second, since $|\partial\Om|=0$.
Their centers therefore have distance at most $R s_e$. Taking the
component in direction $\xi$ gives the support-function estimate
\begin{equation}\label{eq:support-deficit}
 0\le c\cdot\xi+R-h(\xi)\le R s_e\le 2Re .
\end{equation}
Taking the supremum over directions gives the Hausdorff bound. When
$s_e<1$, the lower bound on $h$ gives
$\overline B_{R(1-s_e)}(c)\subset\overline\Om$.
Taking interiors gives the open-ball inclusion.

For sharpness, fix a unit vector $\xi$ and $0<r<R$.
Take $\Om=B_r(0)$ and $x_0=r\xi$. Its boundary curvatures are
$1/r\ge1/R$, and its containing tangent ball has center
$c=-(R-r)\xi$. The farthest point of $\overline B_R(c)$ from
$\overline B_r(0)$ is $c-R\xi$, at distance $2(R-r)$. Thus
\[
 \frac{\dH(\overline B_r(0),\overline B_R(c))}{Re}
 =\frac{2(1-r/R)}{1-(r/R)^n}\longrightarrow 2
 \qquad\text{as }r/R\downarrow0 .
\]
\end{proof}

\begin{proposition}[Geometry from the contact deficit]\label{prop:geometry}
Under the hypotheses of Theorem~\ref{thm:stability}, fix $x_0\in\partial\Om$ and set $c=x_0-R\nu(x_0)$. Then \eqref{eq:domain-stability}--\eqref{eq:hausdorff} and \eqref{eq:lens-stability} hold. In particular,
\begin{equation}\label{eq:sandwich}
 \begin{aligned}
 B_{3R/4}(c)&\subset\Om,\\
 \Om&\subset\overline B_R(c).
 \end{aligned}
\end{equation}
\end{proposition}
\begin{proof}
By the volume obstruction and the rolling theorem,
$|\Om|/(\omega_nR^n)$ lies in $[(1-\delta)^n,1]$.
It follows that $e\le1-(1-\delta)^n\le n\delta$.
Lemma~\ref{lem:volumegeometry} and monotonicity give
\eqref{eq:lens-stability}. At zero the integrand in
\eqref{eq:lens-profile} is $1+O_n(t^2)$, so
$L_n^{-1}(e)=(\omega_n/\omega_{n-1})e+O_n(e^3)$.
Substitution of $1-(1-\delta)^n=n\delta+O_n(\delta^2)$ yields the
stated expansion. Since $e\le1/16$, Lemma~\ref{lem:volumegeometry} gives
\eqref{eq:domain-stability} and \eqref{eq:hausdorff}. The missing volume
is $e\omega_nR^n$. Finally, $1-2n\delta\ge7/8>3/4$, which gives
the inner inclusion in \eqref{eq:sandwich}.
\end{proof}

\section{A quantitative determinant--trace estimate}\label{sec:tensor}
For a positive semidefinite matrix on the level set
$\det A+\tau\tr A=a^n+n\tau a$, the gap $a^n-\det A$ controls
the squared Frobenius distance from $a\Id$. We first establish the
algebraic estimate and then apply it to the matrix in
\eqref{eq:tensorfield}.

\begin{lemma}[Quantitative arithmetic--geometric mean]\label{lem:qamgm}
Let $\lambda_1,\ldots,\lambda_n\ge0$, $n\ge1$, and $\sum_i\lambda_i\le T_1$. Write
\[
 \begin{aligned}
 m&=\frac1n\sum_i\lambda_i,\\
 g&=\left(\prod_i\lambda_i\right)^{1/n}.
 \end{aligned}
\]
Then
\begin{equation}\label{eq:qamgm}
 \sum_i(\lambda_i-m)^2\le2nT_1(m-g).
\end{equation}
\end{lemma}
\begin{proof}
Let $s=n^{-1}\sum_i\sqrt{\lambda_i}$. By AM--GM, $g\le s^2$.
For $i\ne j$, the bound $\lambda_i+\lambda_j\le T_1$ gives
\[
 (\lambda_i-\lambda_j)^2
 \le2T_1(\sqrt{\lambda_i}-\sqrt{\lambda_j})^2.
\]
Both sides vanish for $i=j$. Sum over $i,j$ and use
$\sum_{i,j}(s_i-s_j)^2=2n\sum_i(s_i-\bar s)^2$, where
$\bar s=n^{-1}\sum_i s_i$, to obtain
\[
 \sum_i(\lambda_i-m)^2
 \le2T_1\sum_i(\sqrt{\lambda_i}-s)^2.
\]
The last sum is $n(m-s^2)$, which is at most $n(m-g)$. This proves \eqref{eq:qamgm}, including zero eigenvalues and $n=1$.
\end{proof}

\begin{proposition}[Matrix deficit controls the full tensor]\label{prop:tensor}
Let $A\ge0$ be symmetric, and let $a,\tau>0$. Assume that
\begin{equation}\label{eq:tensor-equation}
 \det A+\tau\tr A=a^n+n\tau a.
\end{equation}
Use $T_1$ from \eqref{eq:trace-upper}, and define the algebraic constant by
\begin{equation}\label{eq:algebra-constant}
 C_{\mathrm{alg}}=\frac{2T_1}{\tau}+\frac{2nT_1}{a^{n-1}}+\frac{a^n}{n\tau^2}.
\end{equation}
Then
\begin{equation}\label{eq:tensor}
 |A-a\Id|_{\HS}^2\le C_{\mathrm{alg}}(a^n-\det A).
\end{equation}
In particular, $\det A=a^n$ implies $A=a\Id$.
\end{proposition}
\begin{proof}
Let $\lambda_i$ be the eigenvalues of $A$ and let $m$ and $g$ be
their arithmetic and geometric means. Write $d=a^n-\det A$.
Lemma~\ref{lem:root} gives $d\in[0,a^n]$, $\tr A\le T_1$, and
\[
 m-a=\frac d{n\tau}.
\]
Since $g\le a$, the factorization of $a^n-g^n$ gives $a-g\le d/a^{n-1}$. Therefore
\[
 m-g\le\left(\frac1{n\tau}+\frac1{a^{n-1}}\right)d.
\]
Apply \eqref{eq:qamgm} and the variance decomposition
\[
 \sum_i(\lambda_i-a)^2=\sum_i(\lambda_i-m)^2+n(m-a)^2.
\]
The last summand is at most $a^nd/(n\tau^2)$ because $d^2\le a^nd$.
The sum on the left is $|A-a\Id|_{\HS}^2$ by orthogonal invariance.
Combining the bounds gives \eqref{eq:tensor}.
\end{proof}

\begin{proposition}[Automatic control of the gradient]\label{prop:automatic-gradient}
Let $n\ge2$, let $a,\tau>0$, and let $\Om$ be a nonempty bounded convex domain with $C^2$ boundary. Suppose that $u$ is a convex $C^2$ solution of \eqref{eq:G} with the constant right-hand side $a^n+n\tau a$ and the contact condition \eqref{eq:contact}. Assume that
\begin{align*}
 \phi_0&>0,\\
 \phi(x)&\in[\phi_0,1)\qquad(x\in\partial\Om).
\end{align*}
Suppose that every boundary principal curvature is at least $1/R$ for some $R>0$, and set
\begin{align*}
 r_0&=\phi_0,\\
 \delta&=1-\frac{r_0}{aR},\\
 T_1&=\frac{a^n+n\tau a}{\tau}.
\end{align*}
If $\delta\in[0,1/(16n)]$, then the normalized gradient $F$ satisfies
\begin{equation}\label{eq:normalized-slope-lipschitz}
 \bigl||F(x)|-|F(y)|\bigr|\le T_1|x-y|
 \qquad(x,y\in\overline\Om)
\end{equation}
and
\begin{equation}\label{eq:automatic-normalized-gradient}
 \|F\|_{L^\infty(\overline\Om)}
 \le r_0+8n^{1/n}T_1R\delta^{1/n}.
\end{equation}
In particular, fix $R_1\ge R$ and $\phi_1\in(0,1)$, and assume $r_0\le\phi_1$. Define
\begin{align}
 Q_1&=\frac{1+\phi_1}{2},\label{eq:automatic-gradient-Q}\\
 \delta_1&=\min\left\{
 \frac1{16n},\frac{1-\phi_1}{2aR_1},
 \left(\frac{1-\phi_1}{16n^{1/n}T_1R_1}\right)^n
 \right\}.\label{eq:automatic-gradient-smallness}
\end{align}
If $\delta\in[0,\delta_1]$, then
\begin{align}
 aR&\le Q_1,\label{eq:automatic-model-gap}\\
 \|F\|_{L^\infty(\overline\Om)}&\le Q_1,\label{eq:automatic-actual-gap}\\
 \|Du\|_{L^\infty(\overline\Om)}&\le\frac{Q_1}{\sqrt{1-Q_1^2}}.\label{eq:automatic-gradient-bound}
\end{align}
In particular, the same $Q_1$ bounds the contact datum on the whole
boundary, since $\phi=F\cdot\nu$.
\end{proposition}
\begin{proof}
Lemma~\ref{lem:root} gives $\det A\le a^n$ and
$\|A\|_{\mathrm{op}}\le\tr A\le T_1$. Set $s=|F|$.
At a point with $p=Du\ne0$, write $\xi=p/|p|$. The similarity
identity and the eigenvalue $W(p)^{-3}$ in the direction of $\xi$
give
\[
 Ds=W(p)^{-3/2}B(p)^{-1/2}A\xi.
\]
Since $\|B(p)^{-1/2}\|_{\mathrm{op}}=W(p)^{3/2}$, we have $|Ds|\le T_1$. The regularizations $s_\varepsilon=\sqrt{\varepsilon^2+|F|^2}$ satisfy the same bound, including at $F=0$. Integrating along segments and letting $\varepsilon\downarrow0$ proves \eqref{eq:normalized-slope-lipschitz} on $\overline\Om$.

Choose a containing tangent ball $\overline B_R(c)$ by
Lemma~\ref{lem:rolling}. Let $S=\{x\in\Om:s(x)\le r_0\}$.
By the image inclusion in Lemma~\ref{lem:cover}, the area formula
with weight $\mathbf1_{\overline B_{r_0}(0)}$ gives
\[
 \omega_nr_0^n\le\int_S\det DF\dd x.
\]
Since $0\le\det DF\le a^n$, we have $|S|\ge\omega_n(r_0/a)^n$. The containing-ball volume bound and Bernoulli's inequality imply
\begin{equation}\label{eq:high-normalized-slope-volume}
 |\Om\setminus S|\le n\omega_nR^n\delta.
\end{equation}
The normalized volume deficit $e=1-|\Om|/(\omega_nR^n)$ likewise
satisfies $e\le n\delta\le1/16$. Lemma~\ref{lem:volumegeometry} then
gives $B_{R/2}(c)\subset\Om$.

Let $x_*\in\overline\Om$ maximize $s$ and set $s_*=s(x_*)$.
It suffices to consider $s_*>r_0$. The image inclusion gives a point
where $F=0$, so \eqref{eq:normalized-slope-lipschitz} implies
$s_*\le2T_1R$. Put $d=s_*-r_0$ and $t=d/(4T_1R)\in(0,1/2]$.
The ball
\[
 \mathcal B=(1-t)x_*+tB_{R/2}(c)
\]
lies in $\Om$ by convexity and has radius $d/(8T_1)$.
Its points are at distance less than $2Rt$ from $x_*$,
so $s>s_*-d/2>r_0$ there. Comparing its volume with
\eqref{eq:high-normalized-slope-volume} gives
\[
 d\le8n^{1/n}T_1R\delta^{1/n}.
\]
This proves \eqref{eq:automatic-normalized-gradient}.

Finally, $r_0\le\phi_1$. The last term in the minimum defining
$\delta_1$ bounds the error in \eqref{eq:automatic-normalized-gradient}
by $(1-\phi_1)/2$, giving \eqref{eq:automatic-actual-gap}. The
middle term gives the same bound on $aR\delta$. Since
$aR=r_0+aR\delta$, this proves \eqref{eq:automatic-model-gap}.
The inverse identity $Du=F/\sqrt{1-|F|^2}$ yields
\eqref{eq:automatic-gradient-bound}.
\end{proof}

\begin{remark}[Dependence on the contact radius]\label{rem:gradient-gap}
The constant in the slope estimate must allow for the size of the gap
$1-r_0$. Indeed, on $\Om_j=B_{R_j}(0)$ with $R_j\uparrow1$, the spherical caps $u_j=-\sqrt{1-|x|^2}$ solve \eqref{eq:G} with $a=1$ and source $1+n\tau$. Their contact data are $\phi_j=R_j$ and their deficits vanish, whereas
\[
 \|Du_j\|_{L^\infty(\overline\Om_j)}
 =\frac{R_j}{\sqrt{1-R_j^2}}.
\]
These norms diverge. Thus small deficit alone does not imply uniform slope control.
\end{remark}

\begin{proposition}[Energy bounds from the contact deficit]\label{prop:energy}
Under the hypotheses of Theorem~\ref{thm:stability}, let $F$ and $A$ be as in \eqref{eq:Fr} and \eqref{eq:tensorfield}. Use $\delta$ from \eqref{eq:deficit}, the trace bound $T_1$ from \eqref{eq:trace-upper}, and $C_{\mathrm{alg}}$ from \eqref{eq:algebra-constant}. Then
\begin{equation}\label{eq:Aenergy}
 \begin{aligned}
 \int_\Om|A-a\Id|_{\HS}^2\dd x&\le C_{\mathrm{alg}}\left(a^n|\Om|-\omega_n r_0^n\right)\\
 &\le n C_{\mathrm{alg}}a^n\omega_nR^n\delta.
 \end{aligned}
\end{equation}
Define the norm comparison factor by
\[
 \Lambda_1=\begin{cases}1,&\text{for \eqref{eq:E}},\\
 (1-Q_1^2)^{-1/2},&\text{for \eqref{eq:G}}.
 \end{cases}
\]
Then
\begin{align}
 \int_\Om|DF-a\Id|_{\HS}^2\dd x&\le n\Lambda_1^2C_{\mathrm{alg}}a^n\omega_nR^n\delta,\label{eq:Fenergy}\\
 \Lip_{\overline\Om}(F-a(\,\cdot-c))&\le L_1,\label{eq:Lip}\\
 L_1&=\Lambda_1 T_1+a.\notag
\end{align}
The Lipschitz bound holds for every center $c$. Since $R\le R_1$,
the right-hand side of \eqref{eq:Fenergy} is bounded by $E_1\delta$,
where
\[
 E_1=n\Lambda_1^2 C_{\mathrm{alg}}a^n\omega_nR_1^n.
\]
The constants $L_1$ and $E_1$ depend only on the parameters of
Theorem~\ref{thm:stability}.
\end{proposition}
\begin{proof}
Integrating \eqref{eq:tensor} and applying Lemma~\ref{lem:cover}
to $\det DF=\det A$ gives the first inequality in \eqref{eq:Aenergy}.
Since $\Om\subset\overline B_R(c)$ and $r_0=aR(1-\delta)$,
\[
 a^n|\Om|-\omega_nr_0^n
 \le a^n\omega_nR^n\bigl[1-(1-\delta)^n\bigr].
\]
Bernoulli's inequality gives the second inequality in \eqref{eq:Aenergy}.
In the curvature case, Proposition~\ref{prop:automatic-gradient}
gives $W(Du)\le\Lambda_1$, and Lemma~\ref{lem:shape} transfers
the energy bound to $DF$. For \eqref{eq:E}, we have $DF=A$.
In both cases, the same norm comparison gives
$\|DF\|_{\mathrm{op}}\le\Lambda_1 T_1$, since $\|A\|_{\mathrm{op}}\le T_1$.
Consequently $\|DF-a\Id\|_{\mathrm{op}}\le L_1$. Integrate along
segments in $\Om$ and use continuity up to the boundary to obtain
\eqref{eq:Lip}.
\end{proof}

\section{From the energy budget to the actual graph}\label{sec:C1}
For $n\ge3$, we use the derivative energy to estimate the deviation of
$F-a(\,\cdot-c)$ from its mean. In dimension two, the endpoint estimate
uses a Neumann problem on the containing disk.

\begin{lemma}[Interpolation from the derivative energy]
\label{lem:energy-interpolation}
Let $n\ge3$ and let $\Om$ be a bounded open convex set satisfying
\eqref{eq:sandwich}, where $R\in[R_0,R_1]$ and $R_0>0$. Let $z$ be a
$C^1$ map on a neighborhood of $\overline\Om$ into a finite-dimensional
Euclidean space, with zero mean on $\Om$ and $\Lip_{\overline\Om}z\le L_1$.
Suppose that, for some $\delta\in[0,1]$,
\[
 \int_\Om|Dz|_{\HS}^2\dd x\le E_1\delta.
\]
Then
\begin{equation}\label{eq:energy-interpolation}
 \|z\|_{L^\infty(\overline\Om)}\le C\delta^{1/n},
\end{equation}
where $C$ depends only on $n,R_0,R_1,L_1,E_1$.
\end{lemma}
\begin{proof}
Write $d=\diam\Om$ and $\mathcal E=\int_\Om|Dz|_{\HS}^2\dd x$.
For $x\in\Om$ and $0<t\le1$, put
\[
 m_t(x)=\frac1{|\Om|}\int_\Om z\bigl(x+t(y-x)\bigr)\dd y.
\]
The zero-mean condition gives $m_1(x)=0$, while the Lipschitz bound gives
\[
 |z(x)-m_t(x)|\le L_1dt.
\]
By convexity, the segments from $x$ to $y\in\Om$ lie in $\Om$.
The fundamental theorem of calculus and Fubini's theorem give
\[
 |m_t(x)|\le\frac{d}{|\Om|}\int_t^1\int_\Om
 \bigl\|Dz\bigl(x+s(y-x)\bigr)\bigr\|_{\mathrm{op}}\dd y\dd s.
\]
The affine change of variables $\xi=x+s(y-x)$ and convexity give
\[
 s^n\int_\Om\bigl\|Dz\bigl(x+s(y-x)\bigr)\bigr\|_{\mathrm{op}}^2\dd y
 \le\mathcal E.
\]
Applying Cauchy--Schwarz in $y$ then gives
\[
 |z(x)|\le L_1dt+
 d\sqrt{\frac{\mathcal E}{|\Om|}}\int_t^1s^{-n/2}\dd s.
\]
Since $n>2$, the last term is at most
$\frac{2d}{n-2}\sqrt{\mathcal E/|\Om|}\,t^{1-n/2}$.
For $\delta>0$, choose $t=\delta^{1/n}$. The energy bound then gives
\[
 |z(x)|\le
 \left(L_1d+\frac{2d}{n-2}\sqrt{\frac{E_1}{|\Om|}}\right)\delta^{1/n}.
\]
If $\delta=0$, then $\mathcal E=0$ and $|z(x)|\le L_1dt$ for every
$t\in(0,1]$, so $z(x)=0$. The ball inclusions give $d\le2R_1$ and
$|\Om|\ge\omega_n(3R_0/4)^n$. Continuity extends the estimate to
$\overline\Om$.
\end{proof}

In dimension two, we first extend the scalar error potential to the
containing disk. The weak-$L^2$ estimate below gives the endpoint
bound without a logarithmic loss.

\begin{lemma}[A controlled scalar extension]\label{lem:controlled-extension}
Let $E\subset\R^n$ be nonempty, closed, and convex. Suppose that $w$
is $C^1$ on a neighborhood of $E$ and $\Lip_E(Dw)\le K_1$, where $K_1\ge0$.
There is $\widehat w\in C^{1,1}(\R^n)$ such that $\widehat w=w$ and
$D\widehat w=Dw$ on $E$, with $\Lip_{\R^n}(D\widehat w)\le2K_1$.
In particular,
\begin{equation}\label{eq:controlled-extension-bound}
 |D\widehat w(z)|\le|Dw(c)|+2K_1|z-c|
 \qquad(c\in E,\ z\in\R^n).
\end{equation}
\end{lemma}
\begin{proof}
If $E$ is a singleton, its affine Taylor polynomial is the desired
extension. Otherwise, for $x\in E$, put $j_x(z)=w(x)+Dw(x)\cdot(z-x)$.
Integration along segments gives $|w(y)-j_x(y)|\le K_1|y-x|^2/2$ for
$x,y\in E$. For distinct $x,y\in E$, let $m=(x+y)/2$. Applying the
remainder bound at $m$ and using $\Lip_E(Dw)\le K_1$ gives
\[
 |j_x(z)-j_y(z)|
 \le K_1\left(\frac{|x-y|^2}{4}+|x-y|\,|z-m|\right).
\]
Young's inequality and the parallelogram identity therefore imply
\[
 |j_x(z)-j_y(z)|\le K_1\bigl(|x-z|^2+|y-z|^2\bigr).
\]
Thus the affine-jet seminorm
\begin{equation}\label{eq:extension-jet-seminorm}
 \Gamma^1(j;E):=2\sup_{\substack{x,y\in E\\x\ne y}}\sup_{z\in\R^n}
 \frac{|j_x(z)-j_y(z)|}{|x-z|^2+|y-z|^2}
\end{equation}
is at most $2K_1$. Le~Gruyer's extension theorem
\cite[Theorem~2.6 and Proposition~2.5]{LeGruyer2009} supplies
$\widehat w$. Comparing its gradient at $z$ and $c$ proves
\eqref{eq:controlled-extension-bound}.
\end{proof}

\begin{lemma}[A measure estimate on a disk]\label{lem:planar-neumann-measure}
Let $D=B_R(c)\subset\R^2$, where $R>0$, and let $P$ be a measurable
symmetric matrix field with $\lambda_0\Id\le P\le\lambda_1\Id$ almost
everywhere, where $0<\lambda_0\le\lambda_1$. Suppose that
$w\in W^{1,2}(D)$, $q\in L^1(D)$, and $g\in L^1(\partial D)$ satisfy
\[
 \int_D PDw\cdot D\chi\dd x
 =\int_{\partial D}g\chi\dd S-\int_Dq\chi\dd x
 \qquad(\chi\in C^\infty(\overline D)).
\]
Here $\dd S$ denotes arc length, and the test functions are restrictions
of smooth functions defined on a neighborhood of $\overline D$. Then
\begin{equation}\label{eq:planar-weak-measure}
 \|Dw\|_{L^{2,\infty}(D)}
 \le C\left(\|q\|_{L^1(D)}+\|g\|_{L^1(\partial D)}\right),
\end{equation}
where $C$ depends only on $\lambda_0,\lambda_1$. Here
$\|Z\|_{L^{2,\infty}(D)}=\sup_{t>0}t|\{x\in D:|Z(x)|>t\}|^{1/2}$.
If also $R\ge R_0>0$, $w\in C^{1,1}(\overline D)$,
$\|Dw\|_{L^\infty(\overline D)}\le M_{w,1}$, and
$\Lip_{\overline D}(Dw)\le K_1$, then
\begin{equation}\label{eq:planar-peak-measure}
 \|Dw\|_{L^\infty(\overline D)}^2
 \le C\left(\|q\|_{L^1(D)}+\|g\|_{L^1(\partial D)}\right),
\end{equation}
where $C=C(\lambda_0,\lambda_1,R_0,M_{w,1},K_1)$.
\end{lemma}
\begin{proof}
For $\zeta\in L^2(D;\R^2)$, the Lax--Milgram theorem and the
Poincar\'e inequality give a unique mean-zero
$\psi_\zeta\in W^{1,2}(D)$ satisfying
\[
 \int_DPD\psi_\zeta\cdot D\chi\dd x=\int_D\zeta\cdot D\chi\dd x
 \qquad(\chi\in W^{1,2}(D)).
\]
Set $T_P\zeta=D\psi_\zeta$.

\emph{The two adjoint estimates.}
Write $\|\cdot\|_{p\to p}$ for the operator norm on $L^p(D;\R^2)$.
For $P=\Id$, denote the operator by $T_0$. It is the orthogonal
projection onto the closed subspace of gradients in $L^2(D;\R^2)$, so
$\|T_0\|_{2\to2}\le1$. The constant-coefficient Neumann estimate on the disk
gives $\|T_0\|_{4\to4}\le C_4$, with $C_4\ge1$ independent of $R,c$; see
\cite[Theorem~4.1 and Lemma~4.2]{KenigLinShen2013}, applied to the identity matrix.
The complexified operator retains the $L^2$ bound and has $L^4$ bound
at most $2C_4$. The Riesz--Thorin theorem~\cite{BerghLofstrom1976} gives
\[
 \|T_0\|_{p\to p}\le(2C_4)^{2-4/p}\qquad(2<p<3).
\]
Set
\[
 \begin{aligned}
 b&=(\lambda_0+\lambda_1)/2,\\
 \mathcal R&=\Id-b^{-1}P,\\
 \kappa&=(\lambda_1-\lambda_0)/(\lambda_1+\lambda_0).
 \end{aligned}
\]
Then $\operatorname*{ess\,sup}_{x\in D}\|\mathcal R(x)\|_{\mathrm{op}}\le\kappa$,
where $\kappa<1$. Choose $p_+\in(2,3)$ sufficiently close to $2$ that
\[
 \kappa(2C_4)^{2-4/p_+}<1,
\]
and put $p_-=p_+/(p_+-1)$. By self-adjointness and duality, $T_0$ has
the same bound at $p_-$. For $p\in\{p_-,p_+\}$ and
$\zeta\in L^2(D;\R^2)\cap L^p(D;\R^2)$, start with $Z_0=0$ and iterate
\[
 Z_{j+1}=T_0(b^{-1}\zeta+\mathcal RZ_j).
\]
The $L^2$ norm of $T_0\mathcal R$ is at most $\kappa<1$, so the iterates
converge in $L^2$. For both adjacent exponents, the geometric series gives
\[
 \|Z_j\|_{L^{p_\pm}(D)}
 \le\frac{b^{-1}(2C_4)^{2-4/p_+}}
 {1-\kappa(2C_4)^{2-4/p_+}}\|\zeta\|_{L^{p_\pm}(D)} .
\]
The limit is a gradient because the gradient subspace is closed.
The fixed-point identity yields the defining variational equation,
so the limit is $T_P\zeta$. An almost-everywhere convergent subsequence
and Fatou's lemma transfer the two norm bounds to this limit. Thus
\begin{equation}\label{eq:planar-adjoint-powers}
 \|D\psi_\zeta\|_{L^{p_\pm}(D)}\le C_\pm\|\zeta\|_{L^{p_\pm}(D)}
 \qquad\bigl(\zeta\in L^2\cap L^{p_\pm}\bigr).
\end{equation}
Translation and dilation reduce the estimates to the unit disk, so the
exponents and constants depend only on $\lambda_0,\lambda_1$.

\emph{Localized potentials and boundary values.}
Let $E\subset D$ be measurable with $m=|E|$, and suppose
$|\zeta|\le\mathbf1_E$. Equation~\eqref{eq:planar-adjoint-powers} gives
\[
 \|D\psi_\zeta\|_{L^{p_\pm}(D)}\le C_\pm m^{1/p_\pm}.
\]
For a smooth mean-zero function, averaging the segment formula gives
\[
 |\psi(x)|\le\frac{2R}{|D|}\int_0^1\int_D
 |D\psi(x+t(y-x))|\dd y\dd t
 \qquad(x\in\overline D).
\]
For $p\in\{p_-,p_+\}$ and $0<t\le1$, convexity, the affine change of
variables, and H\"older's inequality give
\[
 \int_D|D\psi(x+t(y-x))|\dd y
 \le |D|^{1-1/p}\|D\psi\|_{L^p(D)}t^{-2/p}.
\]
When $m>0$, split the $t$-integral at $\sigma=\sqrt{m/|D|}$.
Use $p_+$ on $(0,\sigma)$ and $p_-$ on $(\sigma,1)$. Then
\[
 \begin{aligned}
 \int_0^\sigma t^{-2/p_+}\dd t
 &=\frac{\sigma^{1-2/p_+}}{1-2/p_+},\\
 \int_\sigma^1 t^{-2/p_-}\dd t
 &\le\frac{\sigma^{1-2/p_-}}{2/p_--1}.
 \end{aligned}
\]
For both exponents, substitution of $\sigma$ and $|D|=\pi R^2$ gives
$2R|D|^{-1/p}m^{1/p}\sigma^{1-2/p}=2\sqrt{m/\pi}$. Using the two
gradient bounds yields
\begin{equation}\label{eq:planar-localized-potential}
 \|\psi_\zeta\|_{L^\infty(\overline D)}
 \le\frac2{\sqrt\pi}
 \left(\frac{C_+}{1-2/p_+}+\frac{C_-}{2/p_--1}\right)\sqrt m.
\end{equation}
For $m=0$, the energy solution vanishes. To justify applying the smooth
estimate to $\psi_\zeta$, the two-dimensional Sobolev embedding gives
$\psi_\zeta\in L^{p_+}(D)$. The gradient bound then gives
$\psi_\zeta\in W^{1,p_+}(D)$. Approximate it in this space by smooth
functions on $\overline D$ with zero mean. Since $p_+>2$, the
Sobolev--Morrey embedding gives uniform convergence on $\overline D$.
This proves \eqref{eq:planar-localized-potential} for the continuous
representative of the energy solution.

\emph{Testing the data.}
The same approximation lets us test the conormal identity with
$\psi_\zeta$. The gradients converge in $L^2(D)$, and uniform convergence
of the test functions handles both $L^1$ data terms. Testing the adjoint
equation with $w$ and using the symmetry of $P$ give
\[
 \int_D\zeta\cdot Dw\dd x
 =\int_{\partial D}g\psi_\zeta\dd S-\int_Dq\psi_\zeta\dd x.
\]
Put $M=\|q\|_{L^1(D)}+\|g\|_{L^1(\partial D)}$. The localized
potential estimate gives
\[
 \left|\int_D\zeta\cdot Dw\dd x\right|\le CM\sqrt{|E|}
 \qquad\bigl(|\zeta|\le\mathbf1_E\bigr).
\]
For $E_t=\{x\in D:|Dw(x)|>t\}$, take $\zeta=\mathbf1_{E_t}Dw/|Dw|$,
with value zero where $Dw=0$. Then
\[
 t|E_t|\le CM\sqrt{|E_t|}.
\]
Divide by $\sqrt{|E_t|}$ when $|E_t|>0$ and take the supremum over
$t>0$ to obtain \eqref{eq:planar-weak-measure}.

Finally, put $V=\|Dw\|_{L^\infty(\overline D)}$ and
$K_2=K_1+M_{w,1}/R_0+1$. Since $V\le M_{w,1}$ and $R\ge R_0$,
we have $V\le K_2R$. If $V>0$, choose a maximum point
$x_0\in\overline D$ and set $\rho=V/(2K_2)$, so $\rho\le R/2$.
The set $D\cap B_\rho(x_0)$ contains the disk of radius $\rho/2$
centered at $c+(1-\rho/(2R))(x_0-c)$. The Lipschitz bound gives
$|Dw|\ge V/2$ on that disk. Evaluating the weak norm at level $V/4$
gives the lower bound $\sqrt\pi V^2/(16K_2)$, which, together with
\eqref{eq:planar-weak-measure}, proves \eqref{eq:planar-peak-measure}.
The case $V=0$ is immediate.
\end{proof}

\begin{proposition}[The planar endpoint estimate]\label{prop:planar-endpoint}
Under the hypotheses of Theorem~\ref{thm:stability}, let $n=2$.
For every prescribed containing tangent-ball center $c$,
\[
 \|Du-Dv_c\|_{L^\infty(\overline\Om)}\le C\sqrt\delta,
\]
where $C$ has the same parameter dependence as in Theorem~\ref{thm:stability}.

\end{proposition}
\begin{proof}
Fix the center $c$ and set $D=B_R(c)$ and $w=u-v_c$.
The geometric estimates give $B_{R(1-4\delta)}(c)\subset\Om$ and
$|D\setminus\Om|\le2\pi R^2\delta$.
Let $\mathcal J(p)=p$ in the Hessian case and
$\mathcal J(p)=p/W(p)$ in the curvature case, where the model is
defined on $\overline D$ by the bound $aR\le Q_1<1$ in
Proposition~\ref{prop:automatic-gradient}. We have $F=\mathcal J(Du)$ on
$\overline\Om$ and $\mathcal J(Dv_c(x))=a(x-c)$ on $\overline D$.
In both cases $\mathcal J$ is globally $1$-Lipschitz.

\emph{Uniform bounds and extension.}
The trace bound and, in the curvature case,
Proposition~\ref{prop:automatic-gradient} give
\[
 \begin{aligned}
 \|Dw\|_{L^\infty(\overline\Om)}&\le M_{w,1},\\
 \Lip_{\overline\Om}(Dw)&\le K_1,
 \end{aligned}
\]
where one may take
\[
 \begin{aligned}
 M_{w,1}&=\begin{cases}
 (2T_1+a)R_1,&\text{for \eqref{eq:E}},\\
 2Q_1/\sqrt{1-Q_1^2},&\text{for \eqref{eq:G}},
 \end{cases}\\
 K_1&=\begin{cases}
 T_1+a,&\text{for \eqref{eq:E}},\\
 (T_1+a)(1-Q_1^2)^{-3/2},&\text{for \eqref{eq:G}}.
 \end{cases}
 \end{aligned}
\]
Indeed, in the Hessian case the image-covering property gives a point
$y\in\Om$ with $Du(y)=0$. The Hessian bound $\|D^2u\|_{\mathrm{op}}\le T_1$
then gives $\|Du\|_{L^\infty(\overline\Om)}\le2T_1R_1$ by integration along
segments. In the curvature case, the identity
$D^2u=B(Du)^{-1/2}AB(Du)^{-1/2}$ yields the Hessian bound
$T_1(1-Q_1^2)^{-3/2}$, since $\|A\|_{\mathrm{op}}\le T_1$ and
the square of $\|B(Du)^{-1/2}\|_{\mathrm{op}}$ is at most
$(1-Q_1^2)^{-3/2}$. In the two cases, the model Hessian bounds on
$\overline D$ are $a$ and $a(1-Q_1^2)^{-3/2}$, respectively.

Apply Lemma~\ref{lem:controlled-extension} to $\overline\Om$. Since
$c\in\Om$, comparison with $Dw(c)$ gives a scalar extension $\widehat w$
satisfying
\[
 \begin{aligned}
 \|D\widehat w\|_{L^\infty(\overline D)}&\le M_{w,1}+2K_1R_1,\\
 \Lip_{\R^2}(D\widehat w)&\le2K_1.
 \end{aligned}
\]
Set
\[
 \begin{aligned}
 \widehat h&=\mathcal J(Dv_c+D\widehat w)-\mathcal J(Dv_c),\\
 P&=\int_0^1D\mathcal J(Dv_c+tD\widehat w)\dd t.
 \end{aligned}
\]
Then $\widehat h=PD\widehat w$ on $\overline D$ and
$\widehat h(x)=F(x)-a(x-c)$ on $\overline\Om$. Combining the
$1$-Lipschitz bound for $\mathcal J$ with
$\Lip_{\overline D}(Dv_c)\le K_1$ gives
$\Lip_{\overline D}(\widehat h)\le4K_1$.
The matrix $P$ is symmetric and bounded above by $\Id$. For \eqref{eq:E},
$P=\Id$; for \eqref{eq:G}, the lower bound $\lambda_0\Id$ follows from
the eigenvalues of $B$ with
\[
 \lambda_0=\left[1+\left(
 \frac{Q_1}{\sqrt{1-Q_1^2}}+M_{w,1}+2K_1R_1
 \right)^2\right]^{-3/2}.
\]
Thus the ellipticity bounds depend only on the fixed data.

\emph{The source and boundary masses.}
Put $\widehat q=\operatorname{div}\widehat h$ almost everywhere on $D$.
The bound $\|\widehat q\|_{L^\infty(D)}\le8K_1$ follows from the
Lipschitz estimate. On $\Om$, the trace identity and the equation give
\[
 \begin{aligned}
 \widehat q&=\operatorname{tr}A-2a,\\
 \tau\widehat q&=a^2-\det A.
 \end{aligned}
\]
Since $\det A\le a^2$, we have $\widehat q\ge0$ on $\Om$. The
covered-image estimate gives
$\int_\Om\widehat q\dd x\le(a^2|\Om|-\pi r_0^2)/\tau$.
Using $r_0=aR(1-\delta)$ and the complement-area bound yields
\begin{equation}\label{eq:planar-extended-mass}
 \|\widehat q\|_{L^1(D)}
 \le2\pi R_1^2\left(\frac{a^2}{\tau}+8K_1\right)\delta.
\end{equation}
Write $V=\|D\widehat w\|_{L^\infty(\overline D)}$ and
$V_h=\|\widehat h\|_{L^\infty(\overline D)}$. The Lipschitz bound for
$\mathcal J$ gives $V_h\le V$.
For $y\in\partial D$, let $x$ be the nearest point in $\overline\Om$.
If $y\notin\overline\Om$, then $x\in\partial\Om$ and $y=x+t\nu(x)$,
where the inner-ball inclusion gives $0<t\le4R\delta$. The support
plane at $x$ gives $(x-c)\cdot\nu(x)\ge R(1-4\delta)$.
With $\nu_D(y)=(y-c)/R$, this gives
$\nu_D(y)\cdot\nu(x)\ge1-4\delta$ and hence
$|\nu_D(y)-\nu(x)|\le\sqrt{8\delta}$. If $x=y$, the two outward normals
agree and the same estimates hold with $t=0$. The contact condition
and $|x-c|\le R$ give $\widehat h(x)\cdot\nu(x)\ge-aR\delta$.
For $g=\widehat h\cdot\nu_D$ on $\partial D$, it follows that
\[
 g\ge-R_1(a+16K_1)\delta-V_h\sqrt{8\delta}.
\]
Indeed, the two errors from comparing the vector fields and the normals
satisfy
\[
 \begin{aligned}
 |\widehat h(y)-\widehat h(x)|&\le4K_1|y-x|,\\
 4K_1|y-x|&\le16K_1R\delta,\\
 |\widehat h(x)\cdot(\nu_D(y)-\nu(x))|&\le V_h\sqrt{8\delta}.
 \end{aligned}
\]
The divergence theorem and \eqref{eq:planar-extended-mass} also give
$|\int_{\partial D}g\dd S|\le C\delta$. Combining this signed integral
with the bound for the negative part of $g$ yields
\begin{equation}\label{eq:planar-circle-mass}
 \|g\|_{L^1(\partial D)}\le C\delta+CV_h\sqrt\delta.
\end{equation}
No upper bound for the curvature of $\partial\Om$ is used.

The Lipschitz field $PD\widehat w=\widehat h$ satisfies the weak conormal
identity by the divergence theorem. Apply Lemma~\ref{lem:planar-neumann-measure}
to $\widehat w$ and $P$ with gradient bound $M_{w,1}+2K_1R_1$ and
Lipschitz bound $2K_1$. The two mass estimates give
\[
 V^2\le C_1\delta+C_1V_h\sqrt\delta.
\]
Since $V_h\le V$, Young's inequality gives
$V^2\le(2C_1+C_1^2)\delta$. Restricting to $\overline\Om$ proves
the claim, including $\delta=0$.
\end{proof}

\begin{lemma}[Recovering the affine shift]\label{lem:shift}
Let $\Om$ be a bounded convex $C^2$ domain contained in
$\overline B_R(c)$, and let $F$ be continuous on $\overline\Om$ with
$F\cdot\nu\ge r_0>0$ on $\partial\Om$.
Suppose that $a>0$, $r_0\le aR$, and
$\|F-a(\,\cdot-c)-\ell\|_{L^\infty(\overline\Om)}\le U$ for some
$\ell\in\R^n$.
Then
\begin{equation}\label{eq:shift}
 \begin{aligned}
 |\ell|&\le aR-r_0+U,\\
 \|F-a(\,\cdot-c)\|_{L^\infty(\overline\Om)}&\le aR-r_0+2U.
 \end{aligned}
\end{equation}
\end{lemma}
\begin{proof}
If $\ell\ne0$, minimize $x\mapsto\ell\cdot x$ on $\overline\Om$.
The minimum lies on the boundary, with outward normal
$\nu=-\ell/|\ell|$. At this point the lower bound for $F\cdot\nu$
and the affine approximation give $r_0\le aR-|\ell|+U$.
This proves the first bound, which also holds when $\ell=0$.
The triangle inequality gives the second.
\end{proof}

\begin{proof}[Proof of Theorem~\ref{thm:stability}]
Fix $x_0\in\partial\Om$ and set $c=x_0-R\nu(x_0)$.
Proposition~\ref{prop:geometry} proves the geometric conclusions, including
\eqref{eq:sandwich}.
In the curvature case, Proposition~\ref{prop:automatic-gradient} gives
\begin{equation}\label{eq:Q}
 \begin{aligned}
 \|F\|_{L^\infty(\overline\Om)}&\le Q_1,\\
 aR&\le Q_1.
 \end{aligned}
\end{equation}
For $n=2$, Proposition~\ref{prop:planar-endpoint} already gives the
gradient estimate. For $n\ge3$, define
\begin{equation}\label{eq:centered-error}
 \begin{aligned}
 \ell&=\frac1{|\Om|}\int_\Om\bigl(F(x)-a(x-c)\bigr)\dd x,\\
 z(x)&=F(x)-a(x-c)-\ell,\\
 U&=\|z\|_{L^\infty(\overline\Om)}.
 \end{aligned}
\end{equation}
The map $z$ has zero mean on $\Om$. Since $Dz=DF-a\Id$,
\eqref{eq:Lip} bounds its Lipschitz constant by $L_1$ and
\eqref{eq:Fenergy} gives
\begin{equation}\label{eq:zenergy}
 \int_\Om|Dz|_{\HS}^2\dd x\le E_1\delta,
\end{equation}
with $E_1$ as in Proposition~\ref{prop:energy}.
Lemma~\ref{lem:energy-interpolation} gives $U\le C\delta^{1/n}$.
Lemma~\ref{lem:shift}, together with $aR-r_0=aR\delta$, then yields
\begin{equation}\label{eq:affineF}
 \|F-a(\,\cdot-c)\|_{L^\infty(\overline\Om)}\le C\delta^{1/n}.
\end{equation}
For \eqref{eq:E}, this is the gradient estimate. For \eqref{eq:G},
the inverse map $y\mapsto y/\sqrt{1-|y|^2}$ has Lipschitz constant
$(1-Q_1^2)^{-3/2}$ on $\overline B_{Q_1}(0)$.
By \eqref{eq:Q}, the normalized gradients $F(x)$ and $a(x-c)$
lie in this ball. Applying the inverse map to \eqref{eq:affineF} gives
the gradient estimate. The inequality $aR<1$ also ensures that the
model is smooth on a neighborhood of $\overline\Om$.

In every dimension, the inner-ball inclusion gives $c\in\Om$.
Set $k_c=u(c)-v_c(c)$ and integrate $Du-Dv_c$ along the segment from
$c$ to $x\in\overline\Om$. Its length is at most $R$, so
\[
 \|u-v_c-k_c\|_{L^\infty(\overline\Om)}
 \le R\|Du-Dv_c\|_{L^\infty(\overline\Om)}.
\]
This proves \eqref{eq:C1}, uniformly over the prescribed centers and
the stated parameter ranges.
\end{proof}

\section{Extremizers and sharpness}\label{sec:models}
\begin{proposition}[Model solutions]\label{prop:models}
Fix $a,R>0$ and $\tau\ge0$. On $B_R(c)$, the Hessian model in
\eqref{eq:models} solves \eqref{eq:E} with the constant source $a^n+n\tau a$
and contact datum
\begin{equation}\label{eq:paraboloid-angle}
 \phi=\frac{aR}{\sqrt{1+a^2R^2}}.
\end{equation}
If $aR<1$, then the curvature model solves \eqref{eq:G} with the same source
and contact datum $\phi=aR$. In either case, taking $\phi_0=\phi$ gives
$r_0=aR$, so both obstruction constants are attained.
\end{proposition}
\begin{proof}
For the Hessian model, $Dv_c=a(x-c)$ and $D^2v_c=a\Id$.
These identities give the interior equation. Substituting
$\nu=(x-c)/R$ into the contact condition gives \eqref{eq:paraboloid-angle}.
For the curvature model,
\[
 Dv_c=\frac{a(x-c)}{\sqrt{1-a^2|x-c|^2}}.
\]
Its Hessian is positive definite, and its normalized gradient is
$F=a(x-c)$. Lemma~\ref{lem:shape} gives $K[v_c]=a^n$ and $H[v_c]=na$.
On the boundary, $F\cdot\nu=aR$, as claimed.
In both cases, \eqref{eq:Fr} gives $r_0=aR$. The volume is $\omega_nR^n$
and the boundary principal curvatures are $1/R$. Thus both obstruction
inequalities are attained.
\end{proof}

\begin{corollary}[Zero-deficit rigidity]\label{cor:rigidity}
Under the hypotheses of Theorem~\ref{thm:stability}, suppose $r_0=aR$.
For every prescribed center $c=x_0-R\nu(x_0)$, one has
\[
 \begin{aligned}
 \Om&=B_R(c),\\
 u&=v_c+k_c\quad\text{on }\overline\Om.
 \end{aligned}
\]
Here $k_c=u(c)-v_c(c)$, and the contact datum is the constant given in
Proposition~\ref{prop:models}.
\end{corollary}
\begin{proof}
Since $\delta=0$, the inclusions in \eqref{eq:domain-stability} give
$\overline\Om=\overline B_R(c)$. The open convex set $\Om$ is the interior
of its closure, so $\Om=B_R(c)$. Estimate~\eqref{eq:C1} gives
$u=v_c+k_c$; substituting the model into \eqref{eq:contact} determines the
contact datum.
\end{proof}

\subsection{Radial profiles}\label{sec:radial}
A radial reduction gives the models above and also describes radial
solutions on exterior domains. In this subsection, let $n\ge2$, allow
arbitrary real constants $\tau$ and $f$, and assume only that the contact
datum is a constant $\phi\in(-1,1)$; convexity is not assumed. Write $u(x)=v(\rho)$, where
$\rho=|x-c|$, and put $P(s)=s^n+n\tau s$. Define the scalar radial
component $y$ of $F$ by
\[
 y=\begin{cases}
 v',&\text{for \eqref{eq:E}},\\
 v'/\sqrt{1+(v')^2},&\text{for \eqref{eq:G}},
 \end{cases}
\]
The radial and tangential eigenvalues of $DF$ are $y'$ and $y/\rho$,
the latter with multiplicity $n-1$. Multiplying the resulting radial
equation by $n\rho^{n-1}$ and integrating gives
\begin{equation}\label{eq:radial-first-integral}
 y^n+n\tau\rho^{n-1}y=f\rho^n+\mu,
\end{equation}
where $\mu$ is a constant.

On $B_R(c)$, regularity at the center gives $y(0)=0$. Letting
$\rho\downarrow0$ in \eqref{eq:radial-first-integral} gives $\mu=0$.
The continuous function $y/\rho$ then takes values among the finitely
many real roots of $P-f$, so it is constant. Writing this constant as $a_{\mathrm{rad}}$, which may have either sign,
we obtain the paraboloids and signed spherical caps, with
$f=P(a_{\mathrm{rad}})$ and
\[
 a_{\mathrm{rad}}R=\begin{cases}
 \phi/\sqrt{1-\phi^2},&\text{for \eqref{eq:E}},\\
 \phi,&\text{for \eqref{eq:G}}.
 \end{cases}
\]
If $a_{\mathrm{rad}}=0$, the solution is constant. For positive contact data, the
models in \eqref{eq:models} therefore exhaust the radial solutions up
to an additive constant, without a separate convexity assumption.

On $\R^n\setminus\overline B_R(c)$, the outward normal at the inner
boundary points toward $c$. The tangential eigenvalue
$\lambda(\rho)=y(\rho)/\rho$ has boundary value
\[
 \lambda(R)=
 \begin{cases}
 -\phi/(R\sqrt{1-\phi^2}),&\text{for \eqref{eq:E}},\\
 -\phi/R,&\text{for \eqref{eq:G}}.
 \end{cases}
\]
With $\lambda_R=\lambda(R)$, the first integral becomes
\begin{equation}\label{eq:radial-exterior-branch}
 P(\lambda(\rho))
 =f+[P(\lambda_R)-f](R/\rho)^n.
\end{equation}
We require every exterior profile to be $C^2$ on a neighborhood of
the closed domain. For \eqref{eq:E}, if $f=P(\lambda_R)$, the only
branch is $\lambda\equiv\lambda_R$, even if $P'(\lambda_R)=0$.
Otherwise, differentiating \eqref{eq:radial-exterior-branch} shows
that the branch cannot meet a critical point at a finite radius.
In particular, $P'(\lambda_R)$ must be nonzero. Under this condition,
let $J$ be the component of $\{P'\ne0\}$ containing $\lambda_R$.
An exterior solution exists precisely when $f\in\overline{P(J)}$: the right-hand side of
\eqref{eq:radial-exterior-branch} runs along the segment from
$P(\lambda_R)$ towards $f$, without reaching $f$ at a finite radius.
The inverse of $P|_J$ determines $\lambda$ uniquely, and integrating
$v'=\rho\lambda$ recovers the profile up to a constant.

For \eqref{eq:G}, divide \eqref{eq:radial-first-integral} by $\rho^n$
and let $\rho\to\infty$. The graph condition $|y|<1$ gives $f=0$. If $\tau=0$, the solution is the cone
$v(\rho)=v(R)-\phi(\rho-R)/\sqrt{1-\phi^2}$.
If $\tau\ne0$, a whole exterior solution exists, uniquely up to a
constant, exactly when
\begin{equation}\label{eq:radial-curvature-condition}
 \tau\bigl[\tau R^{n-1}+(-\phi)^{n-1}\bigr]>0.
\end{equation}
The profile uses the inverse of $P$ on the component of $\{P'\ne0\}$
containing $0$, and $v$ is recovered from $v'=y/\sqrt{1-y^2}$.
For $\tau\ne0$, the first integral gives $y=O(\rho^{1-n})$.
If $\mu=0$, the finite-root argument and the decay of $y$ leave only
the plane. If $\mu\ne0$, then $y$ never vanishes. Differentiation gives
\[
 (y^{n-1}+\tau\rho^{n-1})y'
 =-\tau(n-1)\rho^{n-2}y.
\]
For $\mu\ne0$, the coefficient of $y'$ cannot vanish and has the
sign of $\tau$ at infinity. Its sign at $R$ gives
\eqref{eq:radial-curvature-condition}. Conversely, that condition
places the segment from $0$ to $\lambda_R$ in a single noncritical
branch of $P$. The displayed identity then gives $|y|\le|\phi|$,
so the graph condition holds. The nonvanishing of $P'$ at the boundary
gives the required extension regularity.
For $\tau>0$ and $\phi>0$, the condition is automatic in odd dimensions
and is $\tau R^{n-1}>\phi^{n-1}$ in even dimensions.

For $\tau\ne0$ in the curvature case,
$\mu=(-\phi)^n-n\tau R^{n-1}\phi$. The first integral gives
$v'=\mu(n\tau)^{-1}\rho^{1-n}+O(\rho^{3-3n})$.
Thus $v$ has a finite limit at infinity for $n\ge3$. For $n=2$, it equals
$\mu(2\tau)^{-1}\log(\rho/R)$ up to a bounded error.
These exterior domains lie outside the bounded convex setting.
For positive contact data, $v'(R)/R<0$, so the profiles themselves
also fail to be convex near the inner boundary.

\subsection{Optimality constructions}
We return to the positive parameters and bounded convex domains
of Theorem~\ref{thm:stability}.
\begin{proposition}[Optimality of the power]\label{prop:sharp-power}
For either equation and every $n\ge2$, the power $1/n$ cannot be replaced
by a larger power, even on the fixed ball $B_1(0)$ with smooth contact data
and positive definite Hessians. More precisely, for every $\beta>1/n$
there are fixed admissible parameters and a family of solutions $u_t$,
defined for all sufficiently small $t>0$,
whose deficits, computed from the minimum contact data, satisfy
$\delta_t>0$ and tend to zero as $t\downarrow0$,
such that
\[
 \frac{\|Du_t-Dv_0\|_{L^\infty(B_1)}}{\delta_t^\beta}
 \longrightarrow\infty.
\]
For $n\ge3$, one can prescribe $\tau>0$ and the model before choosing
$\beta$. Any $a>0$ is admissible for \eqref{eq:E}, and every spherical
cap with $0<a<1$ is admissible for \eqref{eq:G} on the unit ball. The
curvature families have a common gradient bound and a common contact
upper bound below one for each fixed cap.
\end{proposition}
For $n\ge3$, this establishes optimality among power laws. In dimension two,
Proposition~\ref{prop:planar-sharpness} also rules out every uniform
$o(\sqrt\delta)$ modulus.
\begin{proof}
The case $n=2$ follows from Proposition~\ref{prop:planar-sharpness}.
For $n\ge3$, fix $\beta>1/n$ and choose $k>1$ sufficiently close to one
that $k<\beta(n+k-1)$. Then choose $0<\theta<\min\{1,k-1\}$ and fix $\tau>0$.
Take the prescribed $a>0$ in the Hessian case or $0<a<1$ in the
curvature case. Write
$\mathbb B=B_1(0)$, $\mathbb S=\partial\mathbb B$, and $v=v_0$.
Let $\mathcal P$ denote the interior operator and $\mathcal C$ the
contact operator. At the model, the source and contact datum are $f_*$
and $\phi_*$, respectively:
\[
 \begin{aligned}
 f_*&=a^n+n\tau a,\\
 \mathcal C[u]&=\frac{Du\cdot\nu}{W(Du)}\quad\text{on }\mathbb S,\\
 \phi_*&=\begin{cases}a/\sqrt{1+a^2},&\text{for \eqref{eq:E}},\\
 a,&\text{for \eqref{eq:G}}.\end{cases}
 \end{aligned}
\]

\emph{The augmented linearization.}
Set $k_*=a^{n-1}+\tau$. At $v$, the derivatives have the form
\[
 \begin{aligned}
 \mathcal P'[v]w&=d_*\operatorname{div}(P_v Dw),\\
 \mathcal C'[v]w&=(P_v Dw)\cdot\nu,
 \end{aligned}
\]
where
\[
 (P_v,d_*)=\begin{cases}
 ((1+a^2)^{-3/2}\Id,\ k_*(1+a^2)^{3/2}),&\text{for \eqref{eq:E}},\\
 (\sqrt{1-a^2|x|^2}(\Id-a^2x\otimes x),\ k_*),&\text{for \eqref{eq:G}}.
 \end{cases}
\]
Indeed, the Hessian interior derivative is $k_*\Delta w$.
In the curvature case, $DF[v]=a\Id$ and the variation of the normalized
gradient is $P_v Dw$. This gives both displayed derivatives. The matrix
$P_v$ is smooth, symmetric, and uniformly positive definite. In the
curvature case its eigenvalues are $(1-a^2|x|^2)^{1/2}$ and
$(1-a^2|x|^2)^{3/2}$.

Let $X$ be the zero-mean subspace of
$C^{2,\theta}(\overline{\mathbb B})$.
The map
\[
 (w,\gamma)\longmapsto
 \bigl(d_*\operatorname{div}(P_v Dw),(P_v Dw)\cdot\nu+\gamma\bigr)
\]
is an isomorphism from $X\times\R$ onto
$C^{0,\theta}(\overline{\mathbb B})\times C^{1,\theta}(\mathbb S)$.
For prescribed interior and boundary outputs $(h,g)$, compatibility
determines
\[
 \gamma=\frac1{|\mathbb S|}
 \left(\int_{\mathbb S}g\dd S-d_*^{-1}\int_{\mathbb B}h\dd x\right).
\]
Consider the flat Neumann map
\[
 w\longmapsto (\Delta w,\partial_\nu w),\qquad
 C^{2,\theta}(\overline{\mathbb B})\longrightarrow
 C^{0,\theta}(\overline{\mathbb B})\times C^{1,\theta}(\mathbb S).
\]
Its kernel consists of the constants by Green's identity. The divergence
theorem puts its range in the hyperplane
$\int_{\mathbb B}h_0\dd x=\int_{\mathbb S}g_0\dd S$.
The Neumann existence theorem gives a zero-mean preimage for every
pair in this hyperplane~\cite[Theorem~3.1]{Nardi2014}. Thus the full
operator has Fredholm index zero. Restricting its domain to $X$
preserves the range and removes the kernel, so its index with the same
target is $-1$. The scalar $\gamma$ supplies the complementary direction
$(0,1)$, and the zero-mean Schauder estimate gives a bounded inverse
for the augmented map~\cite[Theorem~4.1]{Nardi2014}.
Constant rescaling gives the Hessian case.

For a fixed spherical cap, put $\lambda_a=(1-a^2)^{3/2}>0$. On the
closed ball $\lambda_a\Id\le P_v\le\Id$, and on its boundary
$P_v\nu=\lambda_a\nu$. Use the value of $\gamma$ determined above.
The weak problem for $w$ has bilinear form
$\int_{\mathbb B}P_v Dw\cdot D\chi$ and right-hand side
\[
 \int_{\mathbb S}(g-\gamma)\chi\dd S
       -d_*^{-1}\int_{\mathbb B}h\chi\dd x .
\]
This functional annihilates constants. Poincar\'e's inequality and
Lax--Milgram give a unique mean-zero $H^1$ solution.
The coefficients are smooth on a neighborhood of the closed ball.
The conormal boundary operator is $\lambda_a\partial_\nu$ on the
sphere and satisfies the complementing condition. Global boundary
regularity for the Neumann problem therefore puts the weak solution
in $C^{2,\theta}(\overline{\mathbb B})$ for the H\"older data above
\cite{ADN1959}. This proves surjectivity. Testing the homogeneous
problem with $w$ gives injectivity on $X\times\R$, and the bounded
inverse theorem gives the Schauder inverse.

The augmented operator also satisfies
\begin{equation}\label{eq:augmented-H2}
 \|w\|_{H^2(\mathbb B)}+|\gamma|
 \le C\left(\|d_*\operatorname{div}(P_v Dw)\|_{L^2(\mathbb B)}
 +\|(P_v Dw)\cdot\nu+\gamma\|_{H^{1/2}(\mathbb S)}\right).
\end{equation}
Indeed, compatibility bounds $|\gamma|$ by the right-hand side.
Testing the weak equation with $w$ and using the trace and zero-mean
Poincar\'e inequalities gives the same bound for $\|w\|_{H^1}$.
The global $H^2$ boundary estimate controls $\|w\|_{H^2}$ by
$\|h\|_{L^2}+\|g-\gamma\|_{H^{1/2}}+\|w\|_{H^1}$
\cite{ADN1959}. For the flat operator one may also use
\cite[Corollary~2.2.2.6]{Grisvard2011}. This proves \eqref{eq:augmented-H2} for both
operators. The constants may depend on $n,\theta,a,\tau$ and are
independent of the perturbation parameter $t$.
We use the norm
\[
 \|w\|_{H^2(\mathbb B)}^2
 =\int_{\mathbb B}\bigl(|w|^2+|Dw|^2+|D^2w|_{\HS}^2\bigr)\dd x.
\]
Using the operator norm for the Hessian instead gives an equivalent
norm, since
\[
 |D^2w|_{\HS}^2\le n\|D^2w\|_{\mathrm{op}}^2.
\]
For the fractional boundary norm, we use
\[
 \|g\|_{H^{1/2}(\mathbb S)}^2
 =\int_{\mathbb S}|g|^2\dd S
 +\int_{\mathbb S}\int_{\mathbb S}
 \frac{|g(x)-g(y)|^2}{|x-y|^n}\dd S_y\dd S_x.
\]

\emph{A localized perturbation and its correction.}
Fix $e\in\mathbb S$ and $\chi\in C_c^\infty(\R^n)$ with
$0\le\chi\le1$, equal to one on $\overline B_{1/8}(0)$ and vanishing
outside $B_{1/4}(0)$. For $0<t<1/2$, define
\[
 g_t(x)=t^k\chi((x-e)/t)\qquad(x\in\mathbb S).
\]
These functions are restrictions of smooth ambient functions. There are
constants $C_{g,0},C_{g,1}>0$, independent of $t$, such that
\begin{align}
 \|g_t\|_{C^{1,\theta}(\mathbb S)}&\le Ct^{k-1-\theta},\label{eq:sharp-g-holder}\\
 \|g_t\|_{H^{1/2}(\mathbb S)}^2&\le Ct^{n+2k-2},\label{eq:sharp-g-sobolev}\\
 C_{g,0}t^{n+k-1}&\le\int_{\mathbb S}g_t\dd S,\label{eq:sharp-g-mass}\\
 \int_{\mathbb S}g_t\dd S&\le C_{g,1}t^{n+k-1}.\notag
\end{align}
The support and the region where $g_t=t^k$ have surface measures
comparable to $t^{n-1}$, giving the mass bounds. The H\"older estimate
follows by differentiating and bounding the difference quotient. For the fractional
estimate, split the double integral at $|x-y|=t$. On the near part use
the Lipschitz bound $Ct^{k-1}$; on the far part use the amplitude bound
$t^k$. At least one point belongs to the support whenever the
integrand is nonzero. The two parts are bounded by $Ct^{n+2k-2}$,
and the $L^2$ term has smaller order.

Apply the implicit function theorem to the continuously differentiable map
\[
 (w,\gamma)\longmapsto
 (\mathcal P[v+w]-f_*,\mathcal C[v+w]-\phi_*+\gamma).
\]
The preceding isomorphism and \eqref{eq:sharp-g-holder} give
$w_t\in X$ and $\gamma_t\in\R$ satisfying
\begin{align}
 \mathcal P[v+w_t]&=f_*\quad\text{in }\mathbb B,\label{eq:sharp-interior}\\
 \mathcal C[v+w_t]&=\phi_*+g_t-\gamma_t\quad\text{on }\mathbb S,\label{eq:sharp-boundary}\\
 \|w_t\|_{C^{2,\theta}}+|\gamma_t|&\longrightarrow0.\label{eq:sharp-small}
\end{align}
The Hessians of $v+w_t$ remain positive definite. Extension from the
smooth closed ball gives the required $C^2$ functions on a neighborhood.

To determine the correction more precisely, write
\[
 \begin{aligned}
 \mathcal P[v+w]-f_*&=d_*\operatorname{div}(P_v Dw)+\mathcal N(w),\\
 \mathcal C[v+w]-\phi_*&=(P_v Dw)\cdot\nu+\mathcal T(w).
 \end{aligned}
\]
In a fixed sufficiently small $C^{2,\theta}$ neighborhood of zero,
smoothness gives $|\mathcal N(w)|\le C(|D^2w|^2+|Dw|^2)$ and
$|\mathcal T(w)|\le C|Dw|^2$. With $\varepsilon_w=\|w\|_{C^{2,\theta}}$,
\begin{align}
 \|\mathcal N(w)\|_{L^2(\mathbb B)}&\le C\varepsilon_w\|w\|_{H^2(\mathbb B)},\label{eq:sharp-N-L2}\\
 \|\mathcal T(w)\|_{H^{1/2}(\mathbb S)}&\le C\varepsilon_w\|w\|_{H^2(\mathbb B)}.\label{eq:sharp-T-half}
\end{align}
For the fractional estimate, write
$\mathcal T(w)(x)=\mathcal Q(x,Dw(x))[Dw(x),Dw(x)]$ with smooth bounded
coefficients. For $|p|,|q|\le\varepsilon_w$,
\[
 |\mathcal Q(x,p)[p,p]-\mathcal Q(y,q)[q,q]|
 \le C\varepsilon_w|p-q|+C\varepsilon_w|q|\,|x-y|.
\]
The first term is controlled by the $H^{1/2}$ seminorm of the trace of
$Dw$. For the second term, the squared factor $|x-y|^2$ makes the kernel
$|x-y|^{-n}$ integrable on $\mathbb S$. The trace theorem yields
\eqref{eq:sharp-T-half}.
Substitute these bounds in \eqref{eq:augmented-H2}. By
\eqref{eq:sharp-small}, the terms proportional to
$\varepsilon_{w_t}\|w_t\|_{H^2}$ can be absorbed on the left, giving
\begin{equation}\label{eq:sharp-H2-control}
 \|w_t\|_{H^2(\mathbb B)}+|\gamma_t|
 \le C\|g_t\|_{H^{1/2}(\mathbb S)}.
\end{equation}
Integrating the two expansions and using the divergence theorem gives
\begin{equation}\label{eq:sharp-gamma-identity}
 |\mathbb S|\gamma_t
 =\int_{\mathbb S}g_t\dd S
 +d_*^{-1}\int_{\mathbb B}\mathcal N(w_t)\dd x
 -\int_{\mathbb S}\mathcal T(w_t)\dd S.
\end{equation}
The quadratic bounds, the trace theorem, and
\eqref{eq:sharp-H2-control} bound the sum of the absolute values of the
last two terms by $C\|g_t\|_{H^{1/2}}^2$. It is $O(t^{n+2k-2})$, whereas
the boundary mass is bounded below by $C_{g,0}t^{n+k-1}$. Since $k>1$,
there are fixed constants $C_{\gamma,0},C_{\gamma,1}>0$ such that, for small $t$,
\begin{equation}\label{eq:sharp-gamma-order}
 \begin{aligned}
 C_{\gamma,0}t^{n+k-1}&\le\gamma_t,\\
 \gamma_t&\le C_{\gamma,1}t^{n+k-1}.
 \end{aligned}
\end{equation}

\emph{The deficit and the error.}
For $u_t=v+w_t$, the actual minimum contact datum is
$\phi_{0,t}=\phi_*-\gamma_t$, because $g_t$ vanishes off its support.
The contact data remain in a fixed compact subinterval of $(0,1)$.
In the Hessian case, the contact-radius map
$s\mapsto s/\sqrt{1-s^2}$ has positive derivative at $\phi_*$; in the
curvature case it is the identity. Hence there are fixed $C_{\delta,0},C_{\delta,1}>0$
such that
\begin{equation}\label{eq:sharp-delta-order}
 \begin{aligned}
 C_{\delta,0}t^{n+k-1}&\le\delta_t,\\
 \delta_t&\le C_{\delta,1}t^{n+k-1}.
 \end{aligned}
\end{equation}
At a maximum of $g_t$, the contact difference is $t^k-\gamma_t$.
The normalization map is $1$-Lipschitz, so \eqref{eq:sharp-gamma-order}
gives
\begin{equation}\label{eq:sharp-gradient-lower}
 \|Du_t-Dv\|_{L^\infty(\mathbb B)}\ge\tfrac12t^k.
\end{equation}
Continuity identifies the supremum on the closed ball with the
essential supremum on the open ball, since each open neighborhood of
a point in the closed ball meets the open ball in a set of positive measure.
In the curvature case, \eqref{eq:sharp-small} also gives
$\|Du_t\|_{L^\infty(\mathbb B)}\le\|Dv\|_{L^\infty(\mathbb B)}+1$
for small $t$.
By the choice of $k$, estimates \eqref{eq:sharp-delta-order} and
\eqref{eq:sharp-gradient-lower} give the claimed divergence. The unit
ball and its prescribed center at the origin are fixed throughout.
\end{proof}

\begin{proposition}[Sharpness of the planar rate]\label{prop:planar-sharpness}
For each equation there are fixed admissible parameters and smooth
strictly convex solutions $u_t$ on $B_1(0)\subset\R^2$, whose deficits, computed from the minimum contact data, satisfy
$\delta_t>0$ and tend to zero, such that
\[
 \begin{aligned}
 C_0\sqrt{\delta_t}&\le\|Du_t-Dv_0\|_{L^\infty(B_1)},\\
 \|Du_t-Dv_0\|_{L^\infty(B_1)}&\le C_1\sqrt{\delta_t}.
 \end{aligned}
\]
The constants $C_0,C_1>0$ are independent of $t$. The contact data
remain in a fixed compact subinterval of $(0,1)$, and the gradients have
a common upper bound. Even with the center prescribed at the origin,
no uniform $o(\sqrt\delta)$ modulus is possible.
\end{proposition}
\begin{proof}[Proof for the Hessian equation]
Set $k_*=a+\tau$ and fix
$0<\varepsilon<\min\{1-(\tau/k_*)^2,a/(2k_*)\}$.
For $0<t\le1$, put $p_t=(1+t)e_1$, $b_t=\sqrt\varepsilon\,t$, and
\[
 \begin{aligned}
 V_t(\rho)&=\frac12\left[\rho\sqrt{\rho^2-b_t^2}
 -b_t^2\log\frac{\rho+\sqrt{\rho^2-b_t^2}}{b_t}\right],\\
 u_t(x)&=k_*V_t(|x-p_t|)+k_*p_t\cdot x-\frac\tau2|x|^2.
 \end{aligned}
\]
On the closed disk, set $\rho=|x-p_t|$. Then $\rho\ge t>b_t$, so
$u_t$ is smooth on a neighborhood of the disk. Differentiation gives
$V_t'(\rho)=\sqrt{\rho^2-b_t^2}$; the radial and tangential eigenvalues
of $D^2u_t+\tau\Id$ are therefore
\[
 \frac{k_*\rho}{\sqrt{\rho^2-b_t^2}},\qquad
 \frac{k_*\sqrt{\rho^2-b_t^2}}\rho.
\]
Their product is $k_*^2$. Since $b_t^2/\rho^2\le\varepsilon$ and
$k_*\sqrt{1-\varepsilon}>\tau$, subtracting $\tau\Id$ gives a positive
lower bound and a finite upper bound for the Hessian, both independent
of $t$. The identity
$\det(A+\tau\Id)=\det A+\tau\operatorname{tr}A+\tau^2$ in dimension two
proves the equation with source $a^2+2\tau a$.

Put $\alpha_t=1-\sqrt{1-b_t^2/\rho^2}$. Direct differentiation gives
\begin{equation}\label{eq:explicit-planar-gradient}
 Du_t=ax+k_*\alpha_t(p_t-x).
\end{equation}
On $\partial B_1$, let $s_t=Du_t\cdot x$ and $\zeta_t=Du_t-s_tx$.
The identities
\[
 \begin{aligned}
 s_t&=a+k_*\alpha_t(p_t\cdot x-1),\\
 p_t\cdot x-1&=(|p_t|^2-1-\rho^2)/2,\\
 \alpha_t&=\frac{b_t^2}{\rho^2(1+\sqrt{1-b_t^2/\rho^2})}
 \end{aligned}
\]
give
\[
 \begin{aligned}
 s_t&\ge a-k_*\varepsilon t^2/2,\\
 |\zeta_t|&\le k_*\varepsilon t.
 \end{aligned}
\]
For small $t$ this gives $s_t\ge a/2$. The contact datum of the
constructed solution is
\[
 \phi_t=\frac{s_t}{\sqrt{1+s_t^2+|\zeta_t|^2}}.
\]
Set $h(s)=s/\sqrt{1+s^2}$ and $\phi_*=h(a)$. Since $h$ is increasing
and $1$-Lipschitz, the component bounds and
$(1+z)^{-1/2}\ge1-z/2$ for $z\ge0$ give
\[
 \phi_t\ge\phi_*-C_{\phi,1}t^2.
\]
Here $C_{\phi,1}=(k_*\varepsilon+k_*^2\varepsilon^2)/2$.
Equation~\eqref{eq:explicit-planar-gradient} also gives
$|Du_t|\le a+k_*\varepsilon$. Thus $\phi_1=h(a+k_*\varepsilon)$
is a uniform upper bound strictly below one.
At $x=-e_1$, the tangential component vanishes and
\[
 s_t(-e_1)=a-
 \frac{k_*\varepsilon t^2}
 {(2+t)(1+\sqrt{1-\varepsilon t^2/(2+t)^2})}.
\]
The denominator is at most six. At $-e_1$ the contact datum is
$h(s_t(-e_1))$, so $\phi_{0,t}=\min_{\partial B_1}\phi_t$ is strictly
below $\phi_*$. Using $r_{0,t}=h^{-1}(\phi_{0,t})$ and
$\delta_t=1-r_{0,t}/a$, monotonicity gives the lower bound below;
the upper bound follows from the contact lower bound and
$(h^{-1})'(z)\le(1+a^2)^{3/2}$ on $[0,\phi_*]$. Thus
\[
 \begin{aligned}
 \frac{k_*\varepsilon}{6a}t^2&\le\delta_t,\\
 \delta_t&\le\frac{(1+a^2)^{3/2}C_{\phi,1}}{a}t^2.
 \end{aligned}
\]
Finally, $\rho-\sqrt{\rho^2-b_t^2}$ decreases with $\rho$. Since
the minimum distance to $p_t$ is $t$, attained at $e_1$,
\eqref{eq:explicit-planar-gradient} gives
\[
 \|Du_t-ax\|_{L^\infty(B_1)}
 =k_*(1-\sqrt{1-\varepsilon})t.
\]
Combining this identity with the two deficit bounds gives the two-sided
rate with fixed parameters.
\end{proof}

\begin{proof}[Proof for the curvature equation]
Fix $0<a<1/20$, $\tau>0$, and $k_*=a+\tau$. Take
\[
 \begin{aligned}
 0&<\varepsilon,\\
 \varepsilon&<\min\{1/64,a/(64k_*)\}.
 \end{aligned}
\]
For $0<t<1/10$, put $b_t=\sqrt\varepsilon\,t$ and choose the orthogonal
unit vectors
\[
 \begin{aligned}
 d_t&=(-a(1+t),0,\sqrt{1-a^2(1+t)^2}),\\
 e_{1,t}&=(\sqrt{1-a^2(1+t)^2},0,a(1+t)).
 \end{aligned}
\]
The lower pole of the model sphere, measured along the axis $\R d_t$,
projects to $(1+t)e_1$ in the horizontal plane. All constants below are
independent of $t$.

\emph{The exact rotational profile.}
For $t/4\le\rho\le3$, define
\[
 \begin{aligned}
 q_t(\rho)&=-\tau\rho+k_*\sqrt{\rho^2-b_t^2},\\
 d_{q,t}(\rho)&=a\rho-q_t(\rho),\\
 z_0(\rho)&=-a^{-1}\sqrt{1-a^2\rho^2},\\
 e_t(\rho)&=-\int_\rho^3\left[
 \frac{q_t(s)}{\sqrt{1-q_t(s)^2}}-
 \frac{as}{\sqrt{1-a^2s^2}}\right]\dd s,\\
 z_t&=z_0+e_t.
 \end{aligned}
\]
Our choice of $\varepsilon$ ensures $b_t<\rho/2$,
$a/2\le q_t/\rho\le a$, and $q_t'\ge a$. The explicit formula also bounds
$q_t'$ from above uniformly. Rationalizing the difference of radial slopes gives
\[
 d_{q,t}(\rho)=\frac{k_*b_t^2}{\rho+\sqrt{\rho^2-b_t^2}}.
\]
The rotational surface
\[
 X_t(y)=y_1e_{1,t}+y_2e_2+z_t(|y|)d_t
\]
has principal curvatures $q_t'$ and $q_t/\rho$ in the orientation
with positive $d_t$ component, since $z_t'=q_t/\sqrt{1-q_t^2}$. Both
curvatures are bounded above and bounded away from zero uniformly.
Differentiating the exact first integral
\[
 q_t^2+2\tau\rho q_t
 =(a^2+2\tau a)\rho^2-k_*^2b_t^2
\]
and dividing by $2\rho$ proves the original curvature equation.
The mean value theorem for $s/\sqrt{1-s^2}$, with $q_t\le a\rho$, gives
\begin{equation}\label{eq:exact-planar-height-error}
 \begin{aligned}
 0&\le e_t(\rho),\\
 e_t(\rho)&\le Cb_t^2\log(3/\rho),\\
 |e_t'(\rho)|&\le Cb_t^2/\rho.
 \end{aligned}
\end{equation}

\emph{The graph over the fixed disk.}
Extend the radial profile by keeping it constant beyond the two
endpoints of its defining interval:
\[
 \widehat z_t(\rho)=z_t(\max\{t/4,\min\{\rho,3\}\}).
\]
Since $q_t\le3a$ and $z_t'=q_t/\sqrt{1-q_t^2}$ on the interval,
the extended profile has Lipschitz constant at most $1/4$. Write
$d_{t,h}=(-a(1+t),0)$ and
$L_t=\operatorname{diag}(\sqrt{1-a^2(1+t)^2},1)$. The horizontal
projection of the extended surface is
\[
 Y_t(y)=L_ty+d_{t,h}\widehat z_t(|y|).
\]
The least singular value of $L_t$ exceeds $0.99$, whereas
$|d_{t,h}|\operatorname{Lip}(\widehat z_t)<1/50$.
For each $x$, the map
$y\mapsto L_t^{-1}(x-d_{t,h}\widehat z_t(|y|))$ is therefore a strict
contraction, with a constant independent of $t$ and $x$. Its fixed
point gives the unique inverse image of $x$ under $Y_t$. The linear
lower bound minus the Lipschitz perturbation gives a Lipschitz inverse,
so $Y_t$ is a global bi-Lipschitz homeomorphism.

Let $s_{\mathrm{off},t}$ be the leftward displacement of
$Y_t(0)$ from the projected pole:
\[
 s_{\mathrm{off},t}=a(1+t)\bigl(z_t(t/4)+a^{-1}\bigr).
\]
The spherical profile and \eqref{eq:exact-planar-height-error} give
\[
 \begin{aligned}
 0&\le s_{\mathrm{off},t},\\
 s_{\mathrm{off},t}&\le Ca\bigl(at^2+b_t^2\log(12/t)\bigr).
 \end{aligned}
\]
In particular, $s_{\mathrm{off},t}=o(t)$, and
$Y_t(0)=(1+t-s_{\mathrm{off},t})e_1$. The Lipschitz bounds imply
\[
 \begin{aligned}
 0.9|y|-s_{\mathrm{off},t}&\le|Y_t(y)-(1+t)e_1|,\\
 |Y_t(y)-(1+t)e_1|&\le1.1|y|+s_{\mathrm{off},t}.
 \end{aligned}
\]
For $|x|\le1$, its distance to $(1+t)e_1$ lies between $t$ and $2+t$.
Consequently, for small $t$,
\begin{equation}\label{eq:exact-planar-inverse-annulus}
 \begin{aligned}
 t/2&\le|Y_t^{-1}(x)|,\\
 |Y_t^{-1}(x)|&\le5/2.
 \end{aligned}
\end{equation}
The inverse images avoid the parts where the profile was extended.
The derivative of $Y_t$ there is invertible, since the linear lower
bound exceeds the Lipschitz perturbation. The inverse function theorem
gives a smooth inverse on a neighborhood of the closed disk. The
vertical component of the resulting graph is
\[
 u_t(x)=a(1+t)(Y_t^{-1}(x))_1+
 \sqrt{1-a^2(1+t)^2}\,z_t(|Y_t^{-1}(x)|).
\]
For $y=Y_t^{-1}(x)$ and $\rho=|y|$, put
$e_\rho=(y_1e_{1,t}+y_2e_2)/\rho$. The corresponding unit normal is
\[
 N_t=-q_t e_\rho+\sqrt{1-q_t^2}\,d_t
\]
Its vertical component is greater than $9/10$, since it is bounded below by
\[
 \sqrt{1-9a^2}\sqrt{1-a^2(1+t)^2}-3a^2(1+t).
\]
This fixes the upward graph orientation and gives a common gradient
bound. The positive principal curvatures then imply that $u_t$ is a
smooth strictly convex solution. The same distance estimates give
\begin{equation}\label{eq:exact-planar-distance-comparison}
 \begin{aligned}
 C^{-1}|x-(1+t)e_1|&\le\rho,\\
 \rho&\le C|x-(1+t)e_1|.
 \end{aligned}
\end{equation}

\emph{The actual contact deficit.}
Set $s_0=\sqrt{1-a^2\rho^2}$ and
$d_{s,t}=\sqrt{1-q_t^2}-s_0$. Rationalizing gives
$0\le d_{s,t}\le Cb_t^2$. The unperturbed normal is
$N_0=-a\rho e_\rho+s_0d_t$. If $\Pi$ denotes horizontal projection,
the unperturbed position $x_{\mathrm{sph}}=\Pi(\rho e_\rho+z_0d_t)$
satisfies $-\Pi N_0=ax_{\mathrm{sph}}$ and $x=x_{\mathrm{sph}}+e_td_{t,h}$.
Write $F_t=Du_t/W(Du_t)$ for the normalized gradient vector. Since
$F_t=-\Pi N_t$, we obtain
\begin{equation}\label{eq:exact-planar-normalized-error}
 F_t(x)-ax=-d_{q,t}\Pi e_\rho-(d_{s,t}+ae_t)d_{t,h}.
\end{equation}
On $|x|=1$, the contact datum is $\phi_t=F_t\cdot x$.
For $x_1\le0$, \eqref{eq:exact-planar-distance-comparison} gives
$\rho\ge C^{-1}$ for a fixed $C>0$; the error formula and
\eqref{eq:exact-planar-height-error} give $\phi_t\ge a-Cb_t^2$.
For $x_1\ge0$, the sign of the height term is essential.
Using $x=\Pi(\rho e_\rho)+z_td_{t,h}$ gives the exact identity
\begin{equation}\label{eq:exact-planar-contact-identity}
 \begin{aligned}
 \phi_t-a={}&\frac{d_{q,t}}{\rho}\bigl(s_0(1+t)x_1-1\bigr)\\
 &+a(1+t)x_1d_{s,t}+a(1+t)x_1\frac{q_t}{\rho}e_t.
 \end{aligned}
\end{equation}
The last two terms are nonnegative. The identity
\[
 (1+t)x_1-1=
 \bigl((1+t)^2-1-|x-(1+t)e_1|^2\bigr)/2
\]
together with \eqref{eq:exact-planar-distance-comparison} and
$1-s_0\le C\rho^2$ implies
$s_0(1+t)x_1-1\ge-C\rho^2$.
Since $d_{q,t}\rho\le Cb_t^2$, we obtain on the entire circle
\begin{equation}\label{eq:exact-planar-contact-lower}
 \phi_t\ge a-Cb_t^2.
\end{equation}
Thus the logarithmic height correction causes no loss in the contact
lower bound. At $x=-e_1$, $\rho$ is bounded above and below by positive
constants. In \eqref{eq:exact-planar-contact-identity}, the last two
terms are nonpositive and the first is at most $-d_{q,t}/\rho$.
Thus $\phi_t(-e_1)\le a-aC_0b_t^2$ for a fixed $C_0>0$.
Take $\phi_{0,t}=\min_{\partial B_1}\phi_t$ and set
$r_{0,t}=\phi_{0,t}$. By the definition of the deficit and
\eqref{eq:exact-planar-contact-lower},
\begin{equation}\label{eq:exact-planar-deficit-two-sided}
 \begin{aligned}
 C_0b_t^2&\le\delta_t,\\
 \delta_t&\le Cb_t^2.
 \end{aligned}
\end{equation}
The error formula gives $F_t-ax\to0$ uniformly, so the contact data lie
in a fixed compact subinterval of $(0,1)$; take $\phi_1=3/4$ for small $t$.

\emph{The matching gradient error.}
At $x=e_1$, the inverse has $y_2=0$. Moreover,
the first coordinate of $Y_t(0)$ is greater than one, since
$s_{\mathrm{off},t}=o(t)$. The first component of $Y_t$ increases strictly
along the $y_1$-axis: its linear slope exceeds the Lipschitz constant of
the perturbation. Hence $y_1<0$ and $\Pi e_\rho=-\sqrt{1-a^2(1+t)^2}\,e_1$.
Both terms in \eqref{eq:exact-planar-normalized-error} point in the
positive $e_1$ direction. The distance comparison gives $\rho\le Ct$, so
\[
 |F_t(e_1)-ae_1|\ge C_{D,0}\varepsilon t.
\]
Here $C_{D,0}>0$ is independent of $t$. Since normalization is
$1$-Lipschitz, the same lower bound holds for the gradient error.
Using the upper deficit bound in \eqref{eq:exact-planar-deficit-two-sided}
and $b_t^2=\varepsilon t^2$ gives the lower bound by a positive multiple
of $\sqrt{\delta_t}$. For the upper bound, the profile estimates on
the inverse annulus give
\[
 \begin{aligned}
 d_{q,t}&\le C\varepsilon t,\\
 d_{s,t}&\le C\varepsilon t^2,\\
 e_t&\le C\varepsilon t^2\log(12/t).
 \end{aligned}
\]
Since $t\log(12/t)\to0$, \eqref{eq:exact-planar-normalized-error} yields
$\|F_t-a(\,\cdot\,)\|_{L^\infty(B_1)}\le Ct$. The fixed gradient bound
puts both $F_t(x)$ and $ax$
in a closed ball of radius strictly less than one. The inverse
normalization $z\mapsto z/\sqrt{1-|z|^2}$ is Lipschitz there, so
$\|Du_t-Dv_0\|_{L^\infty(B_1)}\le Ct$. The lower deficit bound in
\eqref{eq:exact-planar-deficit-two-sided} converts this into the claimed
upper bound by $C\sqrt{\delta_t}$. The disk and its prescribed center are
fixed throughout.
\end{proof}

\begin{remark}[The parameter endpoint]\label{rem:endpoints}
The obstruction estimates hold at $\tau=0$. Uniqueness then uses
positive definite Hessians on the closure, whereas $\tau>0$ permits
nonnegative Hessians. For fixed $a$, both $T_1$ and the tensor constant in
\eqref{eq:algebra-constant} diverge as $\tau\downarrow0$. The estimates
do not give uniform stability in this limit or a quantitative growth
bound for the full planar stability constant. The sharpness example in
Lemma~\ref{lem:volumegeometry} has volume deficit $e\uparrow1$.
At the other endpoint \eqref{eq:lens-stability} gives the first-order
upper coefficient $n\omega_n/\omega_{n-1}$ for the contact deficit
($\pi$ in dimension two). Sharpness of this coefficient for solutions
of the contact-angle problem remains open.
\end{remark}
\section{Entire solutions of the determinant--trace Hessian equation}\label{sec:entire}
The positive trace term forces rigidity when the source vanishes on a
hyperplane, without any growth assumption at infinity.

\begin{theorem}[Rigidity from a zero-source hyperplane]\label{thm:entire-hyperplane}
Let $n\ge2$, $\tau>0$, $\xi\in S^{n-1}$, and $t_0\in\R$. Suppose that
$u\in C^2(\R^n)$ is convex and satisfies
\begin{equation}\label{eq:entire-pde}
 \det D^2u+\tau\Delta u=f\qquad\text{in }\R^n,
\end{equation}
where $f$ is continuous and vanishes on $\{x:\xi\cdot x=t_0\}$. Then there
is a convex $\psi\in C^2(\R)$, with $\psi(t_0)=0$ and $\psi'(t_0)=0$, such that
\begin{equation}\label{eq:entire-hyperplane}
 \begin{aligned}
 u(x)-\psi(\xi\cdot x)&\quad\text{is affine},\\
 f(x)&=\tau\psi''(\xi\cdot x).
 \end{aligned}
\end{equation}
\end{theorem}
\begin{proof}
Let $H_0=\{x:\xi\cdot x=t_0\}$ and $x_0=t_0\xi$. On $H_0$, both
$\det D^2u$ and $\tau\Delta u$ are nonnegative and their sum is zero.
Because $\tau>0$, the positive semidefinite matrix $D^2u$ has zero trace
there, so it vanishes on $H_0$.

Subtract the tangent plane at $x_0$ and call the resulting convex
function $w$. By the supporting-plane inequality, $w\ge0$ everywhere.
Integrating $D^2u=0$ along segments in $H_0$ gives $w=0$ on $H_0$.
For any vector $\zeta\perp\xi$ and every $t\in\R$, apply the
supporting-plane inequality at $x$ with comparison point
$x_0+t\zeta\in H_0$ to obtain
\[
 w(x)+Dw(x)\cdot(x_0-x)+t\,Dw(x)\cdot\zeta\le0.
\]
Since this holds for every real $t$, we have $Dw(x)\cdot\zeta=0$.
Thus $w$ is constant on each hyperplane orthogonal to $\xi$, and
$\psi(s)=w(s\xi)$ gives the stated representation and normalizations.
The Hessian of $u$ is $\psi''(\xi\cdot x)\xi\otimes\xi$. It has
zero determinant for $n\ge2$ and trace $\psi''(\xi\cdot x)$.
Substitution into \eqref{eq:entire-pde} gives the source identity.
\end{proof}

The assumption $\tau>0$ is essential in
Theorem~\ref{thm:entire-hyperplane}. For $\tau=0$, the convex function
$u(x_1,x_2)=x_1^2/2+x_2^4/12$ has $\det D^2u=x_2^2$, which vanishes on
$\{x_2=0\}$. Its Hessian has rank two off that line, so $u$ cannot be
written as a function of one linear coordinate plus an affine function.

\begin{corollary}[Classification for a source depending on one coordinate]\label{cor:entire-source}
Let $n\ge2$, $\tau>0$, $\xi\in S^{n-1}$, and $t_0\in\R$. Let
$h:\R\to[0,\infty)$ be continuous with $h(t_0)=0$. Up to an arbitrary
affine summand, every convex $C^2$ entire solution of \eqref{eq:entire-pde}
with source $f(x)=h(\xi\cdot x)$ is
\begin{equation}\label{eq:entire-source-profile}
 u(x)=\frac1\tau\int_{t_0}^{\xi\cdot x}(\xi\cdot x-s)h(s)\dd s.
\end{equation}
Conversely, every affine perturbation of this function is a convex $C^2$ solution. For $\alpha>0$ and $f(x)=|\xi\cdot x-t_0|^\alpha$, the formula becomes
\begin{equation}\label{eq:entire-power}
 u(x)=\frac{|\xi\cdot x-t_0|^{\alpha+2}}{\tau(\alpha+1)(\alpha+2)}
 \quad\text{up to an affine summand}.
\end{equation}
\end{corollary}
\begin{proof}
Integrating $\tau\psi''=h$ with the two normalizations in
Theorem~\ref{thm:entire-hyperplane} gives the signed integral in
\eqref{eq:entire-source-profile}, valid on both sides of $t_0$.
Conversely, the one-variable profile has second derivative $h/\tau\ge0$.
Its composition with $x\mapsto\xi\cdot x$ has a positive semidefinite
Hessian of rank at most one and therefore solves the equation.
Direct integration gives \eqref{eq:entire-power}; the profile's
second derivative is continuous at $t_0$ because $\alpha>0$.
\end{proof}

The singular range $-1<\alpha<0$ in the Alexandrov classification of
Jin and Xiong~\cite{JinXiong2014} lies outside this $C^2$ setting.

\begin{proposition}[Planar constant-source Liouville theorem]\label{prop:entire-constant}
Let $n=2$, $\tau\ge0$, and $f_1\ge0$ with $f_1+\tau^2>0$. Every
convex $u\in C^2(\R^2)$ solving \eqref{eq:entire-pde} with $f\equiv f_1$
is a polynomial of degree at most two. Its constant Hessian $A\ge0$
satisfies $\det A+\tau\tr A=f_1$. Conversely, every polynomial of degree
at most two with such a Hessian solves the equation.
\end{proposition}
\begin{proof}
Set $d=f_1+\tau^2$ and $w=(u+\tau|x|^2/2)/\sqrt d$.
The planar determinant identity gives
\begin{equation}\label{eq:entire-planar-shift}
 \det D^2w=1.
\end{equation}
We give the Lewy--Liouville argument for the resulting classification.
Convexity makes $Dw$ monotone, so $T(x)=x+Dw(x)$ is expanding:
$|T(x)-T(y)|\ge|x-y|$. In particular, it is injective and proper.
Since $DT=\Id+D^2w$ is invertible, the inverse function theorem makes
the image open; properness makes it closed. Thus $T$ is a global
$C^1$ diffeomorphism of $\R^2$.
Define $\Psi$ by
\[
 \Psi(T(x))=Dw(x)-x.
\]
Differentiation gives
\[
 D\Psi(T(x))=(D^2w(x)-\Id)(D^2w(x)+\Id)^{-1}.
\]
This matrix is symmetric, has trace zero, and has operator norm at most
one: if the eigenvalues of $D^2w$ are $\lambda$ and $\lambda^{-1}$,
its eigenvalues are $(\lambda-1)/(\lambda+1)$ and its negative.
Write $\Psi(y_1,y_2)=(p(y_1,y_2),q(y_1,y_2))$. Symmetry and zero
trace give
\[
 \begin{aligned}
 \partial_1p&=-\partial_2q,\\
 \partial_2p&=\partial_1q.
 \end{aligned}
\]
Thus $\Psi$ is antiholomorphic under the identification of $\R^2$ with
$\mathbb C$. Reflecting the argument gives
$\widetilde\Psi(z)=\Psi(\overline z)$, or explicitly
\[
 \widetilde\Psi(y_1+i y_2)=p(y_1,-y_2)+i q(y_1,-y_2).
\]
This map satisfies the Cauchy--Riemann equations on all of $\mathbb C$.
Reflection is an isometry, so the operator-norm bound above gives
\[
 |\widetilde\Psi'(z)|\le1\qquad(z\in\mathbb C).
\]
Liouville's theorem applied to the bounded entire function
$\widetilde\Psi'$ makes that derivative constant. Hence $D\Psi$ is a
constant real matrix $L$. The matrix $\Id-L$ is invertible,
as follows from the displayed formula at any one point. Solving that
formula yields
\[
 D^2w=(\Id-L)^{-1}(\Id+L).
\]
Thus $D^2w$ is constant, so both $w$ and $u$ are polynomials of degree
at most two. Substitution gives $\det A+\tau\tr A=f_1$ for the constant
Hessian $A\ge0$ and proves the converse. The normalized equation
\eqref{eq:entire-planar-shift} is the setting of J\"orgens' classical planar
theorem; see \cite[Section~2]{JinXiong2014}.
\end{proof}

\appendix
\section{Supplementary verification material}\label{sec:formal}
Companion Lean~4~\cite{deMouraUllrich2021} sources, a
statement-to-declaration index, pinned dependencies and reconstruction
records are supplied separately for independent inspection.
The index identifies the manuscript revision it accompanies and
the statements covered by the formal development, including the radial
classification and the exterior height asymptotics in
Section~\ref{sec:radial}, the planar phase equivalence in
Section~\ref{sec:intro}, and the centered height estimate in
\eqref{eq:C1}. It also records the total-curvature variation, the
first and second variations of the Hessian and curvature energies,
and the $C^2$ approximation argument in Section~\ref{sec:unique}.
For Lemma~\ref{lem:volumegeometry}, the verification relates the exact
translated-ball volume to $L_n$, inverts the volume bound, and gives
explicit remainder estimates for the small-deficit expansion. The
internally tangent balls establish sharpness of the global coefficient $2$.

For the fixed-cap linear estimates in Proposition~\ref{prop:sharp-power},
an alternative proof uses coordinates on the unit ball. Put
$s(x)=\sqrt{1-a^2|x|^2}$, $h(x)=(1+\sqrt{1-a^2})/(1+s(x))$, and
$y=h(x)x$. This change of variables fixes the sphere pointwise and
transforms the quadratic form with coefficient $P_v$ into a scalar
Dirichlet form with weight $\sigma(y)=s(x)^2h(x)^{2-n}$. The weight
is smooth and positive on the closed ball for each fixed $0<a<1$.
Dividing the transformed equation by $\sigma$ gives the Laplacian
with drift $D\log\sigma$. The drift defines a compact perturbation
of the augmented Neumann map on the H\"older spaces used above.

\section*{Declaration of Generative AI Use}

During the preparation of this manuscript, the authors used OpenAI Codex
to edit the English prose and improve readability. They also used it to
assist in developing and checking parts of the mathematical arguments
and in refining some of the examples. The authors take full responsibility
for the mathematical results, proofs, and final text of the article.

\end{document}